\documentclass[a4paper,10pt]{article}

\usepackage[utf8]{inputenc}
\usepackage[T1]{fontenc}
\usepackage{amsmath,amssymb,amsthm,mathtools}
\usepackage[margin=2.6cm]{geometry}
\usepackage{enumitem}
\usepackage[colorlinks=true,linkcolor=blue,citecolor=blue]{hyperref}

\theoremstyle{plain}
\newtheorem{theorem}{Theorem}[section]
\newtheorem{proposition}[theorem]{Proposition}
\newtheorem{lemma}[theorem]{Lemma}
\newtheorem{corollary}[theorem]{Corollary}
\theoremstyle{remark}
\newtheorem{remark}[theorem]{Remark}
\numberwithin{equation}{section}

\newcommand{\eps}{\varepsilon}
\newcommand{\T}{\mathbb T}
\newcommand{\R}{\mathbb R}
\newcommand{\D}{\mathcal{D}}
\newcommand{\Rone}{\mathcal R_1}
\newcommand{\PP}{\mathbb P}
\newcommand{\FP}{\mathcal F_P}
\newcommand{\FK}{\mathcal F_K}
\newcommand{\FT}{\mathcal F_T}
\newcommand{\norm}[1]{\left\lVert #1\right\rVert}

\title{Sharp asymptotic stability of the 2D Boussinesq equations with damped velocity and relaxation towards IPM}

\author{Roberta Bianchini\thanks{Consiglio Nazionale delle Ricerche, IAC, via dei Taurini 19, 00185 Rome, Italy. roberta.bianchini@cnr.it} \,\, \& Valerio Conti\thanks{University of L'Aquila, Via Vetoio, Coppito, 67100 L'Aquila, Italy. valerio.conti@graduate.univaq.it}}

\date{}
\begin{document}
\maketitle
\begin{abstract}
This result proves the asymptotic stability of the stratified density $\rho_s=-y$ in the two-dimensional Boussinesq equations with damped velocity, in the regularity class $H^k(\mathbb T \times \mathbb R)$, for all $k>2$. In the limit of infinite damping, this model converges to the Incompressible Porous Media (IPM) equations. Tracking the dependency on the relaxation parameter, we later show the validity of this singular limit in $H^k$, $k>2$. Such regularity class $H^k$ with $k>2$ is sharp, since the model (without damping) and the limiting system (IPM) are known to be ill-posed in $H^2$. The main difficulty is the density-vorticity coupling of the Boussinesq equations, which prevents us from importing the methods used for IPM. To overcome this issue, we use a good unknown and a set of suitable anisotropic energies.   
\end{abstract}

\section{Introduction}
We consider the two-dimensional Boussinesq system with damping, with gravity
acceleration $g=1$ and background density $\rho_s(y)=-y$, on
$\D=\T\times\R$:
\begin{equation}\label{eq:in_system}
\begin{cases}
\partial_tb+u\cdot\nabla b-u_2=0,\\
\partial_tu+\dfrac{u}{\eps}+\nabla p=-u\cdot\nabla u-b\,e_2,\\
\nabla\cdot u=0,
\end{cases}
\qquad e_2:=\begin{pmatrix}0\\1\end{pmatrix}.
\end{equation}
Here $u=(u_1,u_2)$ is the velocity field, $b$ is the buoyancy, and $p$ is the
pressure. System \eqref{eq:in_system} models the dynamics of perturbations, governed by the
damped, density-dependent incompressi\-ble Euler equations under the Boussinesq approximation \cite{pedlosky}, around
the hydrostatic steady state
\[
(\rho,u,p)=(\rho_s(y),0,p_s(y)),\qquad p_s'(y)=-\rho_s(y).
\]
The stratification is stable, $\partial_y\rho_s<0$. Among all stratified
equilibria, we consider the affine profile $\rho_s=-y$, so that
$\rho_s'$ is constant.

\medskip
\noindent\textbf{Vorticity formulation.} Let
\[
\omega:=\nabla^\perp\cdot u=\partial_yu_1-\partial_xu_2,\qquad
u=\nabla^\perp\phi=(\partial_y\phi,-\partial_x\phi),\qquad\Delta\phi=\omega .
\]
Then $u_2=\partial_x(-\Delta)^{-1}\omega$ and
\[
\begin{cases}
\partial_tb-(-\Delta)^{-1}\partial_x\omega=-u\cdot\nabla b,\\[2pt]
\partial_t\omega+\dfrac{\omega}{\eps}-\partial_xb=-u\cdot\nabla\omega .
\end{cases}
\]
The two-dimensional Boussinesq equations are the basic model for applications to geophysical fluids \cite{pedlosky}. Specifically, the evolution near \emph{stable} stratification $\rho_s(y)$ with $\rho_s'(y)<0$ is relevant for applications in oceanography \cite{dauxois, akylas}, atmospheric science and astrophysics \cite{pedlosky, majda}. From the mathematical (and, specifically, PDEs) standpoint, the two-dimensional Boussinesq equations are extremely rich: although they can be formally viewed as a \emph{small density perturbation} of the two-dimensional, incompressible Euler equations with variable density, the density/buoyancy forcing  $-be_2$ in the vorticity equation can generate a density-vorticity feedback leading to vorticity accumulation, instantaneous blow-up of critical norms (ill-posedness in critical energy space) \cite{BMZ2026} despite stabilization of the \emph{stable} stratification $\rho_s(y)$ with $\rho_s'(y)<0$. When the background stratification is \emph{unstable} $\rho_s(y)$ with $\rho_s'(y)>0$, the Rayleigh-Taylor instability can lead to finite-time blow-up in well-posedness spaces \cite{EP2023}. Blow-up is also known for the forced equations \cite{CLMZ2025}. Moreover, small scale formation (growth of Sobolev norms) has been proven under symmetry conditions \cite{kiselev1, kiselev2}. In our \emph{stable} setting  $\rho_s'(y)<0$, the two-dimensional Boussinesq equations with damped velocity $-\frac{u}{\varepsilon}$ in \eqref{eq:in_system} are a model for electrocapillarity \cite{CCL2019}. Some version of the damped Boussinesq (damped buoyancy) equations is used for the description of the Quasi-Biennial Oscillation (periodic wind reverse in the stratosphere \cite{RNV2019}). Mathematically, the Boussinesq equations with damped velocity share a strong connection with the Incompressible Porous Media (IPM) equations in the limit of infinite damping \cite{BCP2022}. 
Global-in-time existence for small data, and the related asymptotic stability of steady states, is an interesting question for this system - especially if close to the critical regularity as in our case, where $H^2$ is the critical space in the Sobolev scale. In fact, without damping, the system is ill-posed in $H^2$ (\cite{BMZ2026}) and no stability result beyond the timescale $\delta^{-2}$ in high regularity (denoting by $\delta$ the size of the small initial data) is known \cite{JW2026}. In this work, we answer positively the question of global-in-time regularity for small data near the stably stratified, linear, density profile and prove the relaxation limit towards IPM in sharp regularity $H^{2+}(\mathbb T \times \mathbb R)$.

\subsection{Main result} 
The main result of this work is the \emph{asymptotic stability} of the steady state $(\rho_s, u_s)=(-y,0)$ of the two-dimensional Boussinesq equations with damped velocity, for perturbations $(b, u)$ in the \emph{slightly subcritical} space $H^{k}(\D)$, $k>2$. If
\[
\rho(t, x, y)=\rho_s(y)+b(t, x, y), \qquad u(t, x, y)=(u_1(t, x, y), u_2(t, x, y)), \qquad P(t,x,y)=p_s(y)+p(t,x,y)
\]
satisfy the damped Boussinesq equations
\begin{align}\label{eq:original}
    \begin{cases}
        \partial_t \rho + u \cdot \nabla \rho =0, \\
        \partial_t u + u \cdot \nabla u + \nabla P + \frac{u}{\eps}=- \rho e_2, \\
        \nabla \cdot u =0,
    \end{cases}
\end{align}
then $(b, u, p)$ satisfies the perturbed system \eqref{eq:in_system}. We show that initially small perturbations $(b, u)$ remain small in $H^k$, $k>2$, for all times. In particular, as $t\to\infty$, the buoyancy perturbation $b(t)$ converges strongly in $L^2$ to $b^*_{\rm in}:=\rho^*_{\rm in}+y$, where $\rho^*_{\rm in}$ is the vertical decreasing rearrangement of the initial density $\rho_{\rm in}=-y+b_{\rm in}$. In the second part of our result, we prove that, on the long time scale $t=\tau/\eps$, the buoyancy perturbation converges strongly, as $\eps\to0$, to the solution of the Incompressible Porous Media (IPM) equation near the steady state $\rho_s(y)=-y$. Our result is stated below.

\begin{theorem}\label{thm:main}
Let $k>2$. There exist $\delta_0,\eps_0>0$ and $C>0$, depending only on $k$, such that the following holds for every $\eps\in(0,\eps_0]$. If
\[
\|b_{\rm in}\|_{H^{k}(\D)}+\|u_{\rm in}\|_{H^{k}(\D)} \le \delta\le\delta_0,
\]
then the solution $(b, u)$ to \eqref{eq:in_system} with initial data $(b_{\rm in}, u_{\rm in})$ exists globally in time and satisfies
\[
\|b(t)\|_{H^{k}(\D)}+\|u(t)\|_{H^{k}(\D)} \le C \delta\qquad\text{for all } t\ge0.
\]
Moreover, $b(t)$ converges strongly to $b^*_{\rm in}$, with
\begin{equation} \label{conv_b_b*}
    \|b(t)-b^*_{\rm in}\|_{L^2(\D)} \le C\delta\,(\eps t)^{-k/2}, \qquad t \ge \eps^{-1}.
\end{equation}
Finally, for every $T>0$, the rescaled buoyancy $b^\eps(\tau, x, y):=b(\tau/\eps, x, y)$ satisfies
\[
b^\eps \to \bar b \quad\text{in } C\big([0,T];H^{k'}_{\rm loc}(\D)\big)\quad\text{as }\eps\to0,\qquad\text{for every }k'\in[0,k),
\]
where $\bar b$ is the solution to the stable IPM equation with the same initial data $\bar b(0)=b_{\rm in}$:
\begin{equation}\label{eq:IPM_limit}
    \begin{cases}
        \partial_\tau \bar b + \bar u \cdot \nabla \bar b = \bar u_2, \\
        \bar u=-\nabla \bar p - \bar b\, e_2,\\
        \nabla \cdot \bar u =0.
    \end{cases}
\end{equation}
\end{theorem}
\begin{remark}[A comment on our result]
Our result is twofold. 1) \underline{\emph{For small but fixed $\eps$ and $t\rightarrow \infty$}}, we prove that small $H^{2+}$ perturbation of the stratified profile $\rho_s(y)=-y$ remain of the same size for all times; furthermore, we show that the buoyancy perturbation converges (in energy norm) to the vertical rearrangement of the initial density. \\
2) \underline{\emph{For any fixed $T>0$ and $\eps \rightarrow 0$}}, we prove that classical solutions to the damped, stable Boussinesq equations strongly converge to classical solutions to the stable IPM equation, along the long times $t=\tau/\eps$. 
\end{remark}
\begin{remark}[Possible extensions]
    1) \underline{\emph{Stratification}}. Our result can be adapted to handle the general class of stratified equilibria $\rho_s(y)$ with $\rho_s'(y)<0$, as in the IPM case in \cite{BJPW2025}. Since this extension would simply require adapting the related technical parts of \cite{BJPW2025} to our context without additional information, we choose to study only the affine profile $\rho_s(y)=-y$ for clarity and simplicity. \\
    2) \underline{\emph{Other domains}}. Our argument likely covers the case of the domain $\mathbb T \times [0,1]$ for a class of symmetric data as in \cite{CCL2019} under suitable boundary conditions preserving the symmetries. The case of non-symmetric data (and more general boundary conditions) is substantially more difficult and open even in higher regularity. In $\mathbb R^2$, the absence of a spectral gap makes the decay rates very different, already at the linearized level, and, accordingly, this case requires another approach (see \cite{BCSW2026} for the IPM equation). 
\end{remark}


\subsection{A comment about the strategy}
The two main difficulties behind our results are: 1) the buoyancy-vorticity coupling of the Boussinesq \emph{system}, which prevents us from applying all the arguments in \cite{BJPW2025} that are specific to scalar transport equations; 2) the singular parameter $\eps \in (0, 1)$, which requires careful estimates. 

We use the hidden IPM structure of \eqref{eq:in_system} to obtain decay of
$\norm{u}_{L^2}$ (Section~\ref{sec:decay}) and $\norm{u_2}_{H^2}$ (Section~\ref{sec:H2}). By interpolation with the
dissipated $H^k$ norm, this gives the time integrability of
$\norm{\nabla u_2}_{L^\infty}$, for every
$k>2$. This is exactly what is needed to close the high-order energy
estimates in later sections. 

The overall idea behind our strategy goes as follows: for $\eps$ sufficiently small, our system \eqref{eq:in_system} formally converges to the IPM equation. This suggests to introduce an auxiliary variable (see \cite{BCP2022})
\[z:=\omega-\eps \partial_x b \quad \text{in} \quad \eqref{eq:z}\]
quantifying the distance between this system and the IPM equation. Deriving an equation for this variable $z$ and for its antiderivative $w:=\Delta^{-1}\nabla^\perp z$, we can construct a \emph{dissipative} energy functional $2\FT+\norm{w}_{L^2}^2$ (in Lemma \ref{lem:F_T}). Rewriting the dissipation term by means of the potential energy (an idea from \cite{BJPW2025} and previously \cite{Park2024} (see also \cite{DGL2025})), we then obtain the decay $\FP(t)+\norm{u(t)}_{L^2}^2\lesssim\delta^2(\eps t)^{-k}$ in \eqref{U.1}. This is the essential starting point for all the subsequent technical estimates. Note that the rest of the proof is not simply a mere adaptation of the IPM strategy in \cite{BJPW2025}. In particular, proving this result in sharp regularity $H^k$ with $k>2$ requires showing time integrability of $\norm{\nabla u_2}_{L^\infty}$, which decays faster than $\norm{\nabla u_1}_{L^\infty}$ as horizontal derivatives $u_2=(-\Delta)^{-1}\partial_x \omega$ are involved in $u_2$ and the Boussinesq system is anisotropic due to the action of gravity. This is a key obstruction, which we overcome taking inspiration from the IPM proof in \cite{BJPW2025}, but with substantial differences (the proof in \cite{BJPW2025} exploits the scalar-transport structure of IPM, which we do not have!). Our strategy to bound a time-averaged version of $\norm{u_2}_{H^2}$ is to introduce suitable anisotropic energies (see Proposition \ref{prop:aniso}).

\subsection{Linear decay}
The pointwise decay rates for the linear system are collected below. 
\begin{lemma}[Decay rates for the linearized damped Boussinesq system]\label{Decay Rates Linear}
There is $\eps_0>0$ such that for any $k>2$ and $0<\eps\le\eps_0$, consider the linear part of system \eqref{eq:in_system} on $\mathcal D=\T\times\R$,
\[\begin{cases}
\partial_tb=u_2,\\
\partial_tu+\frac u\eps+\nabla p=-b\,e_2,\\
\nabla\cdot u=0,
\end{cases}
\]
with initial data $(u_{\rm in}, b_{\rm in})\in H^k(\D)$ having zero horizontal average,
\[
\int_\T u_{\rm in}(x,y)\,dx=\int_\T b_{\rm in}(x,y)\,dx=0 .
\]
Let $\delta_0>0$ be such that $\norm{u_{\rm in}}_{H^k}+\norm{b_{\rm in}}_{H^k}\le \delta_0$. There exists $C_k>0$, independent of $\eps$ and $t$, such that for all $t>0$
\begin{align}
\norm{b(t)}_{L^2}&\le C_k\,(\eps t)^{-k/2}\delta_0,\label{decay_b}\\
\norm{u(t)}_{L^2}&\le C_k\,\eps\,(\eps t)^{-(k+1)/2}\,\delta_0,\label{decay_u_L2}\\
\norm{u(t)}_{H^2}&\le C_k\,\eps\,(\eps t)^{-(k-1)/2}\,\delta_0,\label{decay_u}\\
\norm{u_2(t)}_{H^2}&\le C_k\,\eps\,(\eps t)^{-k/2}\,\delta_0.\label{decay_u2}
\end{align}
\end{lemma}

\begin{proof}
The horizontal average is preserved, so in Fourier variables $\xi=(\xi_1,\xi_2)$ we have $|\xi|\ge|\xi_1|\ge1$. In vorticity form, we have
\[
\widehat b'=\frac{i\xi_1}{|\xi|^2}\,\widehat\omega,\qquad
\widehat\omega'=-\frac1\eps\,\widehat\omega+i\xi_1\widehat b .
\]
Let $a:=\xi_1^2/|\xi|^2\in[|\xi|^{-2},1]$. The eigenvalues solve $\lambda^2+\lambda/\eps+a=0$; for $\eps\le\eps_0$ they are real, with
\[
\lambda_s\in[-2\eps a,-\eps a],\qquad\lambda_f\le-\frac1{2\eps}.
\]
The fast mode (associated to the fast eigenvalue $\lambda_f$) is bounded by $C\big(|\widehat b_{\rm in}|+|\widehat u_{\rm in}|\big)e^{-t/(2\eps)}$. On the slow mode, $|\widehat b|\lesssim\big(|\widehat b_{\rm in}|+\eps|\widehat u_{\rm in}|\big)e^{-\eps at}$ and, since $\widehat\omega=\frac{|\xi|^2}{i\xi_1}\widehat b'$,
\[
|\widehat u|=\frac{|\widehat\omega|}{|\xi|}\lesssim\eps\,a^{1/2}|\widehat b|,\qquad
|\widehat u_2|=a^{1/2}|\widehat u|\lesssim\eps\,a\,|\widehat b| .
\]
Finally, since $x^me^{-x}\le C_m$ and $a\ge|\xi|^{-2}$, for $m\ge p$ we have, setting $x=\eps a t$
\[
a^p e^{-\eps at}\le C_m(\eps t)^{-m}a^{p-m}\le C_m(\eps t)^{-m}|\xi|^{2(m-p)} .
\]
We take $p=0,\frac12,\frac12,1$ for $b$, $u$, $u$ and $u_2$, and $m=p+\frac{k-j}2$, where $j=0$ for the $L^2$ norms and $j=2$ for the $H^2$ norms. This gives \eqref{decay_b}--\eqref{decay_u2}.
\end{proof}
\section{The bootstrap argument}
Since we work with small data, the strategy is based on a bootstrap argument. A crucial point is the use of the following \emph{good unknowns}. 
\subsection{The good unknown $z$}
We write $\Rone=\partial_x\Lambda^{-1}$, $\Lambda=(-\Delta)^{1/2}$, for the
first Riesz transform, and introduce the good unknown
\[
z:=\omega-\eps\,\partial_xb .
\]
A direct computation, using $\partial_xu_2=\Rone^2\omega$ and
$\omega=z+\eps\partial_xb$, gives
\begin{equation}\label{eq:z}
\partial_tz+\frac{z}{\eps}+u\cdot\nabla z
=-\eps\Rone^2z-\eps^2\Rone^2\partial_xb+\eps\,\partial_xu\cdot\nabla b .
\end{equation}
For later use, we also introduce the antiderivative
\begin{equation}
    w:=\Delta^{-1}\nabla^\perp z,
\end{equation}
which satisfies the equation in \eqref{eq:w}. As will be clarified later, these unknowns measure the distance between our system and IPM, allowing us to exploit the IPM structure hidden in our system. 
\subsection{Bootstrap assumption}
The bootstrap assumptions are stated below. 

For $k>2$, we set
\[
\mathcal E_T(t):=\norm{b(t)}_{H^k}^2+\norm{u(t)}_{H^k}^2+\norm{z(t)}_{H^{k-1}}^2
+\frac1\eps\int_0^t\norm{u(\tau)}_{H^k}^2\,d\tau+\frac1\eps\int_0^t\norm{z(\tau)}_{H^{k-1}}^2\,d\tau,
\]
and we assume, for some $T>0$ and $0<\delta\ll1$,
\begin{equation}\label{Bootstrap:1}
\mathcal E_T(t)<8\delta^2\qquad\text{for all }t\in[0,T].
\end{equation}
Hereafter, $\norm{f}_{H^s}^2=\norm{f}_{L^2}^2+\norm{f}_{\dot H^s}^2$, and
$C$ denotes a constant depending only on $k$,
which may change from line to line.

\section{Toolbox}
The tools from \cite{BJPW2025} are stated without proof (the proofs can be found there). 
\begin{lemma}[{\cite[Lemma 2.3]{BJPW2025}}]\label{lem:dyadic}
Let $n>1$, $0<t_1<T\le\infty$ and $f:[t_1,T)\to[0,\infty)$. Assume that
\[
\frac1t\int_{t/2}^{t}f(s)\,ds\le A\,t^{-n}\qquad\text{for all }t\in[2t_1,T).
\]
Then $\displaystyle\int_{t_1}^{T}f(s)\,ds\le C_n\,A\,t_1^{1-n}$, with
$C_n:=\frac{2^{1-n}}{1-2^{1-n}}$.
\end{lemma}
The proof is in \cite[Lemma 2.3]{BJPW2025}. 

\begin{lemma}[Averaged Gr\"onwall {\cite[Lemma 2.4]{BJPW2025}}]\label{lem:avg_gronwall}
Let $H,f,g,h\ge0$ in $[0,T]$ such that
\[
\frac{\rm d}{\rm dt}H\le-f+h\,H+g\qquad\text{in }[0,T].
\]
Suppose that there exist $A,n>0$ such that, for all $t\in[0,T]$,
\[
\frac2t\int_{t/2}^tH\le\frac{A}{t^n},\qquad
\frac2t\int_{t/2}^tg\le\frac{A}{t^{n+1}},\qquad
\int_0^Th\le1 .
\]
Then, there exists $C>0$, independent of $A$ and $T$, such that
\[
\frac2t\int_{t/2}^tf\le C\,\frac{A}{t^{n+1}}\qquad\text{for all}\quad t\in[0,T].
\]
\end{lemma}
The proof is in \cite[Lemma 2.4]{BJPW2025}. 

We shall use the following extension of \cite[Lemma A.1]{Park2024} (proved for $p=2$) to the case $p>1$.


\begin{lemma}\label{lem:A.1}
Let $p>1$ and $\eps,\beta,\gamma,M>0$. Let $f,g\ge0$ and $\alpha>0$ be
measurable on $[0,T]$, and let $h\ge0$ be absolutely continuous on $[0,T]$ with
\begin{equation}\label{A.1}
h\le M(f+g),\qquad
h'\le-\frac{\gamma}{\eps}\Big(\beta\,\frac{f^p}{\alpha^{p-1}}+g\Big)
\quad\text{a.e. on }[0,T].
\end{equation}
Then, setting
$t_0:=\frac{Mp}{\gamma(p-1)}\,\eps$ and $C_p=C(p)>0$,
for every $T>0$
\begin{equation}\label{A.2}
h(T)\le\Big(\frac{t_0}{T}\Big)^{\frac{p}{p-1}}h(0)
+C_p\,M^{\frac{p}{p-1}}\Big(\frac{\eps}{\gamma\beta}\Big)^{\frac1{p-1}}
\frac1{T^{\frac{p}{p-1}}}\int_{0}^{T}\alpha(s)\,ds .
\end{equation}
\end{lemma}
\begin{proof}
By \eqref{A.1}, $h'\le0$ a.e., so $h$ is nonincreasing. By convexity of
$x\mapsto x^p$, for $\lambda>0$, $x\ge0$: $x^p\ge p\lambda^{p-1}x-(p-1)\lambda^p$.
Setting $x=\frac f \alpha$,
\[
\frac{f^p}{\alpha^{p-1}}\ge p\lambda^{p-1}f-(p-1)\lambda^p\alpha .
\]
For $t\ge t_0$ set $\mu(t):=\frac{Mp}{(p-1)t}$ and choose
$\lambda(t)$ with $\frac{\gamma\beta}{\eps}p\lambda^{p-1}=\mu$. Since
$\mu\le\gamma/\eps$ and $h\le M(f+g)$, we have
\[
h'\le-\mu f-\frac{\gamma}{\eps}g+(p-1)\frac{\gamma\beta}{\eps}\lambda^p\alpha
\le-\frac{\mu}{M}\,h+(p-1)\frac{\gamma\beta}{\eps}\lambda^p\alpha .
\]
Let $C:=C_p\,M^{\frac{p}{p-1}}\big(\frac{\eps}{\gamma\beta}\big)^{\frac1{p-1}}$.

\noindent\underline{\emph{Case $T\ge t_0$.}} For $t\ge t_0$,
$(p-1)\frac{\gamma\beta}{\eps}\lambda^p=C\,t^{-\frac{p}{p-1}}$, so
\[
\frac{\rm d}{{\rm d}t}\Big(t^{\frac{p}{p-1}}h\Big)\le C\,\alpha .
\]
Integrating on $[t_0,T]$, using $h(t_0)\le h(0)$ and
$\int_{t_0}^T\alpha\le\int_0^T\alpha$ gives \eqref{A.2}.

\noindent\underline{\emph{Case $T<t_0$.}} Here \eqref{A.2} follows from
$h(T)\le h(0)\le (t_0/T)^{\frac{p}{p-1}}h(0)$.
\end{proof}

\begin{lemma}\label{lem:commutator}
Let $s>1$ and $0<\sigma\le\min\{s-1,\tfrac12\}$. Let $\omega\in H^{s}(\D)$ and
$u=\nabla^\perp\Delta^{-1}\omega$. Then, for any $f\in H^s(\D)$,
\[
\big\|[|D|^s,u\cdot\nabla]f\big\|_{L^2}
\lesssim\|\nabla u\|_{L^\infty}\|f\|_{\dot H^s}+\|\omega\|_{H^{s-\sigma}}\|f\|_{H^{1+\sigma}}
\lesssim\|\omega\|_{H^{\max\{1+\sigma,\,s-\sigma\}}}\,\|f\|_{H^s},
\]
where the (implicit) constants depend only on $s$ and $\sigma$ and $|D|$ denotes a generic derivative.
\end{lemma}

\begin{proof}
Since $[|D|^s,u\cdot\nabla]f=\sum_{i=1}^2[|D|^s,u_i]\,\partial_if$, the
Kato-Ponce commutator estimate in $L^p$ from \cite{KP88} gives,
for $\frac1p+\frac1q=\frac12$ with $1<p,q<\infty$,
\[
\big\|[|D|^s,u_i]\,\partial_if\big\|_{L^2}\lesssim
\|\nabla u\|_{L^\infty}\big\||D|^{s-1}\nabla f\big\|_{L^2}
+\big\||D|^su\big\|_{L^p}\|\nabla f\|_{L^q}.
\]
We choose $p=\frac2\sigma$ and $q=\frac2{1-\sigma}$. The first term is
bounded by $\|\nabla u\|_{L^\infty}\|f\|_{\dot H^s}$.

For the second term, we use the
Sobolev embeddings (in two space dimensions) $H^{1-2/p}(\D)\hookrightarrow L^p(\D)$ and
$H^{1-2/q}(\D)\hookrightarrow L^q(\D)$ (namely
$H^{1-\sigma}\hookrightarrow L^{2/\sigma}$ and $H^{\sigma}\hookrightarrow L^{2/(1-\sigma)}$),
\[
\big\||D|^su\big\|_{L^p}\lesssim\big\||D|^{s-1}\omega\big\|_{L^p}
\lesssim\|\omega\|_{H^{s-\sigma}},\qquad
\|\nabla f\|_{L^q}\lesssim\|\nabla f\|_{H^\sigma}\lesssim\|f\|_{H^{1+\sigma}}.
\]
This proves the first inequality.

For the second inequality, we have
$\|\nabla u\|_{L^\infty}\lesssim\|\nabla u\|_{H^{1+\sigma}}\lesssim\|\omega\|_{H^{1+\sigma}}$,
and $\|f\|_{H^{1+\sigma}}\le\|f\|_{H^s}$.
\end{proof}

\section{Time decay and energy structure}\label{sec:decay}
A key idea of our proof is to exploit the connection between the IPM equation and our system. 
\subsection{The IPM structure}
Given the buoyancy $b$ solving \eqref{eq:in_system}, we introduce the
associated IPM velocity $v$ by the Darcy law:
\begin{equation}\label{eq:IPM}
\frac{v}{\eps}=-\nabla P_D-b\,e_2,\qquad\nabla\cdot v=0 .
\end{equation}
Taking the divergence gives $P_D=(-\Delta)^{-1}\partial_yb$. Hence, denoting by
$\PP=\mathrm{Id}+\nabla(-\Delta)^{-1}\nabla\cdot$ the Leray projector,
\begin{equation}\label{eq:v}
v=-\eps\,\PP(b\,e_2)=-\eps\Big(\nabla(-\Delta)^{-1}\partial_yb+b\,e_2\Big),
\qquad
\widehat v(\xi)=\eps\Big(\frac{\xi_1\xi_2}{|\xi|^2},-\frac{\xi_1^2}{|\xi|^2}\Big)\widehat b(\xi).
\end{equation}
In particular
\begin{equation}\label{eq:v-b}
|\widehat v(\xi)|=\eps\,\frac{|\xi_1|}{|\xi|}\,|\widehat b(\xi)|,
\qquad
\norm{\partial_xb}_{L^2}=\eps^{-1}\norm{v}_{\dot H^1},\qquad
\norm{v}_{\dot H^s}\le\eps\norm{\Rone b}_{\dot H^s}\le\eps\norm{b}_{\dot H^s}.
\end{equation}
Let $w:=u-v$. Subtracting \eqref{eq:IPM} from the momentum equation in
\eqref{eq:in_system},
\begin{equation}\label{eq:w}
\partial_tw+\frac{w}{\eps}+\nabla\Pi=-\mathfrak M,\qquad\nabla\cdot w=0,
\qquad\mathfrak M:=\partial_tv+u\cdot\nabla u,
\end{equation}
with $\Pi:=p-P_D$. 

\begin{remark}(On the good unknowns $z$ and $w$) Comparing $w$ and $z$ in \eqref{eq:z}, note that
\begin{align}
    w=u-v=\nabla^\perp\Delta^{-1}(\omega-\eps\partial_xb)=\nabla^\perp\Delta^{-1} z.
\end{align}
Therefore, in the computations below, we might replace
\begin{align*}
    \norm{w}_{L^2} \simeq \norm{z}_{\dot H^{-1}}\quad \text{(recall that} \, \norm{u}_{L^2}\simeq \norm{\omega}_{\dot H^{-1}}).
\end{align*}
    
\end{remark}

Since $\partial_tb=u_2-u\cdot\nabla b$, differentiating
\eqref{eq:v} in time gives
\[
\partial_tv=-\eps\,\PP(\partial_tb\,e_2)
= -\eps\,\PP(u_2\,e_2) + \eps\,\PP\big((u\cdot\nabla b)\,e_2\big).
\]
Thus $\mathfrak M=\mathfrak M_1+\mathfrak M_2$, with linear part
$\mathfrak M_1:= -\eps\,\PP(u_2\,e_2)$ and nonlinear part $\mathfrak M_2:=\mathfrak N+u\cdot\nabla u$, where $\mathfrak N := \eps\,\PP\big((u\cdot\nabla b)\,e_2\big)$.

\begin{lemma}\label{lem:M}
For every $\eta>0$ there exists $C_\eta>0$ such that
\[
\norm{\mathfrak M_1}_{L^2}\le\eps\norm{u}_{L^2},
\qquad
\norm{\mathfrak M_2}_{L^2}\le C_\eta\norm{u}_{L^2}\big(\norm{u}_{H^{2+\eta}}+\eps\norm{b}_{H^{2+\eta}}\big).
\]
In particular, under \eqref{Bootstrap:1} with $k\ge2+\eta$ and $\eps\le1$,
$\norm{\mathfrak M_2}_{L^2}\le C_\eta\,\delta\,\norm{u}_{L^2}$.
\end{lemma}

\begin{proof}
Since $\PP$ is an orthogonal projector on $L^2$,
$\norm{\mathfrak M_1}_{L^2}\le\eps\norm{u_2}_{L^2}$ and
$\norm{\mathfrak N}_{L^2}\le\eps\norm{u\cdot\nabla b}_{L^2}$. By H\"older's
inequality and $H^{1+\eta}\hookrightarrow L^\infty$,
\[
\norm{\mathfrak M_2}_{L^2}
\le\norm{u}_{L^2}\big(\norm{\nabla u}_{L^\infty}+\eps\norm{\nabla b}_{L^\infty}\big)
\le C_\eta\norm{u}_{L^2}\big(\norm{u}_{H^{2+\eta}}+\eps\norm{b}_{H^{2+\eta}}\big).
\]
The last claim follows from
$\norm{u}_{H^{2+\eta}}+\norm{b}_{H^{2+\eta}}\le\norm{u}_{H^k}+\norm{b}_{H^k}\le4\sqrt2\,\delta$.
\end{proof}

We also need the following. 
\begin{lemma}\label{lem:R1b}
We have
\[
\eps\norm{\partial_xb}_{H^{k-1}}\le\norm{u}_{H^k}+\norm{z}_{H^{k-1}},
\qquad
\eps\norm{\Rone b}_{\dot H^k}=\eps\norm{\partial_xb}_{\dot H^{k-1}}
\le\norm{u}_{\dot H^k}+\norm{z}_{\dot H^{k-1}},
\]
and the same holds with $H^{k-1}$, $\dot H^{k-1}$ replaced by $L^2$.
\end{lemma}
\begin{proof}
We have $\eps\partial_xb=\omega-z$. Moreover
$\norm{\omega}_{\dot H^{s}}=\norm{u}_{\dot H^{s+1}}$ for every $s\ge0$,
because $\nabla\cdot u=0$.
\end{proof}

\subsection{The Boussinesq energy structure}
Let $\rho:=-y+b$ be the total density, so that $\partial_t\rho+u\cdot\nabla\rho=0$ by \eqref{eq:original}. Under the bootstrap assumptions \eqref{Bootstrap:1} ensuring that $b$ is small, the total density $y\mapsto\rho(t,x,y)$ is strictly decreasing. Let $\rho^*_{\rm in}=\rho^*_{\rm in}(y)$ be the vertical decreasing rearrangement of $\rho_{\rm in}$ (see \cite[Section 1.2]{BJPW2025}), introduce the inverse 
\[\Phi_{\rm in}^*(s):=(\rho^*_{\rm in})^{-1}(s)=\frac{1}{2\pi}\int_{\mathbb T} \Phi_{\rm in} (x, s) \, dx, \quad \text{where}\quad \rho_{\rm in}(x, \Phi_{\rm in}(x, s))=s,\] and the rearrangement of the perturbation $b^*_{\rm in}:=\rho^*_{\rm in}+y$. Since $\rho$ is transported by a divergence-free velocity, $\rho(t)$ and $\rho^*_{\rm in}$ are equimeasurable for all times. Let
\[
\FP(t):=\int_\D\int_{\rho^*_{\rm in}(y)}^{\rho(t,x,y)}\big(y-\Phi_{\rm in}^*(s)\big)\,ds\,dx\,dy,\qquad\FK(t):=\frac12\int_\D|u|^2\,dx\,dy,
\qquad\FT:=\FP+\FK .
\]
The integrand of $\FP$ is nonnegative because $\Phi_{\rm in}^*(s)$ is decreasing
\[
\partial_s \Phi_{\rm in}^*(s)=\frac{1}{\partial_y\rho^*_{\rm in}(\Phi^*_{\rm in}(s))}<0.
\]
Then $\FP\ge 0$. Let $G(s)$ be a primitive $G'(s)=\Phi_{\rm in}^*(s)$. Then, pointwise,
\[
\int_{\rho^*_{\rm in}(y)}^{\rho(t,x,y)}\big(y-\Phi_{\rm in}^*(s)\big)\,ds
= y\big(\rho(t,x,y)-\rho^*_{\rm in}(y)\big)+G(\rho^*_{\rm in}(y))-G(\rho(t,x,y)).
\]
We claim that, by equimeasurability, it holds
\begin{equation}\label{eq:vanish}
\int_\D\Big(G(\rho^*_{\rm in}(y))-G(\rho(t,x,y))\Big)\,dx\,dy=0.
\end{equation}
Indeed, for $S>0$, we can write
\begin{align*}
    \int_{\{|\rho^*_{\rm in}|<S\}} G(\rho_{\rm in}^*(y)) \, dx \, dy& = \int_{\mathbb T} \int_{\{|\rho^*_{\rm in}(\cdot)|<S\}} G(\rho_{\rm in}^*(y)) \, dy \, dx =  {2\pi\int_{-S}^{S}} G(s) \, |\partial_s \Phi^*_{\rm in}(s)| \, ds
\end{align*}
and, similarly, denoting $\Phi(s)=\Phi(t, x, s)$ the function such that $\rho(t, x, \Phi(t, x, s))=s$, we have
\begin{align*}
    \int_{\{|\rho(t)|<S\}} G(\rho (t, x, y)) \, dx \, dy& = \int_{\mathbb T} \int_{\{|\rho(t,x,\cdot)|<S\}} G(\rho (t, x, y)) \, dy \, dx =  \int_{\mathbb T} \int_{-S}^{S} G(s) \, {|}\partial_s \Phi(s)| \, ds{\, dx}
\end{align*}
and the two contributions {coincide} by equimeasurability, since $\frac1{2\pi}\int_\T\Phi(t,x,s)\,dx=\Phi^*_{\rm in}(s)$. If $b(t)-b^*_{\rm in}$ has compact support in $y$, the two domains of integration coincide for $S$ large, which gives \eqref{eq:vanish}, and the general case follows by density.

Therefore, if $(1+|y|)\,(b-b^*_{\rm in})\in L^1(\D)$,
\[
\FP(t)=\int_\D y\big(\rho(t,x,y)-\rho^*_{\rm in}(y)\big)\,dx\,dy=\int_\D y\big(b(t,x,y)-b^*_{\rm in}(y)\big)\,dx\,dy .
\]
Moreover, since $\partial_t\rho=-u\cdot\nabla\rho$, $\nabla\cdot u=0$ and $\int_\D y\,u_2=-\int_\D y\,\partial_x\phi=0$, we have $\frac{\rm d}{\rm dt}\FP=\int_\D\rho\,u_2=\int_\D b\,u_2$, which cancels with the buoyancy term in $\frac{\rm d}{\rm dt}\FK$. Therefore, the total energy
\begin{equation}
    \label{eq:tot_energy}
    \FT(t):=\mathcal{F}_P(t)+\mathcal F_K(t)
\end{equation}
is dissipated:
\[
\frac{\rm d}{\rm dt}\FT=-\frac1\eps\norm{u}_{L^2}^2,
\qquad
\FT(t)+\frac1\eps\int_0^t\norm{u}_{L^2}^2\,d\tau=\FT(0).
\]
By \cite[Proposition 2.6]{BJPW2025}, the potential energy satisfies
\begin{equation}\label{eq:FP}
0\le\FP\simeq\norm{b-b^*_{\rm in}}_{L^2}^2\le C\norm{\partial_xb}_{L^2}^2 .
\end{equation}
This property, combined with the following estimate, allows us to prove the decay of the kinetic energy.

\begin{lemma}\label{lem:F_T}
There exists $\eps_0,\delta_0>0$ such that, if $\eps\le\eps_0$ and
\eqref{Bootstrap:1} holds with $\delta\le\delta_0$, then
\[
\frac{\rm d}{\rm dt}\Big(2\FT+\norm{w}_{L^2}^2\Big)
\le-\frac1{3\eps}\Big(\norm{w}_{L^2}^2+\norm{u}_{L^2}^2+\norm{v}_{L^2}^2\Big).
\]
\end{lemma}

\begin{proof}
Taking the $L^2$ inner product of \eqref{eq:w} with $w$ (the pressure term
vanishes since $\nabla\cdot w=0$) and using Lemma~\ref{lem:M},
\[
\frac12\frac{\rm d}{\rm dt}\norm{w}_{L^2}^2+\frac1\eps\norm{w}_{L^2}^2
\le\norm{\mathfrak M}_{L^2}\norm{w}_{L^2}
\le(\eps+C\delta)\norm{u}_{L^2}\norm{w}_{L^2}
\le\frac1{2\eps}\norm{w}_{L^2}^2+\frac\eps2(\eps+C\delta)^2\norm{u}_{L^2}^2 .
\]
Hence $\frac{\rm d}{\rm dt}\norm{w}_{L^2}^2\le-\frac1\eps\norm{w}_{L^2}^2+\eps(\eps+C\delta)^2\norm{u}_{L^2}^2$.
Since $\norm{v}_{L^2}^2\le2\norm{w}_{L^2}^2+2\norm{u}_{L^2}^2$,
\[
-\norm{w}_{L^2}^2\le-\frac13\big(\norm{w}_{L^2}^2+\norm{v}_{L^2}^2\big)+\frac23\norm{u}_{L^2}^2 .
\]
Adding $2\frac{\rm d}{\rm dt}\FT=-\frac2\eps\norm{u}_{L^2}^2$, we get
\[
\frac{\rm d}{\rm dt}\big(2\FT+\norm{w}_{L^2}^2\big)
\le-\frac1{3\eps}\big(\norm{w}_{L^2}^2+\norm{v}_{L^2}^2\big)
-\frac1\eps\Big(\frac43-\eps^2(\eps+C\delta)^2\Big)\norm{u}_{L^2}^2 .
\]
The conclusion follows for $\eps^2(\eps+C\delta)^2\le1$.
\end{proof}
\subsection{$L^2$ decay}
By \eqref{eq:FP}, \eqref{eq:v-b} and the interpolation
$\norm{v}_{\dot H^1}\le\norm{v}_{L^2}^{\frac{k-1}{k}}\norm{v}_{\dot H^k}^{\frac1k}$,
\[
\FP\le C\eps^{-2}\,\norm{v}_{L^2}^{\frac{2(k-1)}{k}}\norm{v}_{\dot H^k}^{\frac2k},
\]
that is,
\begin{equation}\label{V.1}
\norm{v}_{L^2}^2\ge c\,\eps^{\frac{2k}{k-1}}\,
\FP^{\frac{k}{k-1}}\,\norm{v}_{\dot H^k}^{-\frac{2}{k-1}} .
\end{equation}
Plugging \eqref{V.1} into Lemma~\ref{lem:F_T},
\begin{equation}\label{V.2}
\frac{\rm d}{\rm dt}\Big(2\FT+\norm{w}_{L^2}^2\Big)
\le-\frac1{3\eps}\bigg(c\,\eps^{\frac{2k}{k-1}}\,
\frac{\FP^{\frac{k}{k-1}}}{\norm{v}_{\dot H^k}^{\frac{2}{k-1}}}
+\norm{w}_{L^2}^2+\norm{u}_{L^2}^2\bigg).
\end{equation}

\begin{lemma}[Time integrability of $\norm{v}_{\dot H^k}^2$]\label{lem:alpha}
Under \eqref{Bootstrap:1} on $[0,T]$,
\[
\int_0^T\norm{v(\tau)}_{\dot H^k}^2\,d\tau\le16\,\eps\,\delta^2 ,
\]
uniformly in $T$.
\end{lemma}

\begin{proof}
By \eqref{eq:v-b} and Lemma~\ref{lem:R1b},
$\norm{v}_{\dot H^k}\le\eps\norm{\Rone b}_{\dot H^k}\le\norm{u}_{\dot H^k}+\norm{z}_{\dot H^{k-1}}$.
Integrating in time and using \eqref{Bootstrap:1},
$\int_0^T\norm{v}_{\dot H^k}^2\le2\int_0^T\big(\norm{u}_{H^k}^2+\norm{z}_{H^{k-1}}^2\big)
\le16\eps\delta^2$.
\end{proof}

\begin{proposition}[$L^2$ decay]\label{prop:L2_decay}
Assume \eqref{Bootstrap:1} on $[0,T]$ and
$\norm{b_{\rm in}}_{H^k}^2+\norm{u_{\rm in}}_{H^k}^2\le\delta^2$. There is $C>0$,
independent of $T$, $\eps\in(0,\eps_0]$ and $\delta$, such that for all
$t\in[0,T]$ 
\begin{equation}\label{U.1}
\FP(t)+\norm{w(t)}_{L^2}^2+\frac{1}{2}\norm{u(t)}_{L^2}^2\le\frac{C\,\delta^2}{1+(\eps t)^{k}},
\end{equation}
and
\begin{equation}\label{U.2}
\frac1t\int_{t/2}^{t}\norm{u(\tau)}_{L^2}^2\,d\tau\le\frac{C\,\eps\,\delta^2}{t}\,
\min\big\{1,(\eps t)^{-k}\big\}.
\end{equation}
\end{proposition}
\begin{proof}
We apply Lemma~\ref{lem:A.1} to \eqref{V.2} with
\[
h:=2\FT+\norm{w}_{L^2}^2,\quad f:=\FP,\quad
g:=\norm{w}_{L^2}^2+\norm{u}_{L^2}^2,\quad\alpha:=\norm{v}_{\dot H^k}^2,
\quad p:=\tfrac{k}{k-1}.
\]
Then $p-1=\frac1{k-1}$, $\frac{p}{p-1}=k$,
$\alpha^{p-1}=\norm{v}_{\dot H^k}^{2/(k-1)}$, and $0\le h\le2(f+g)$. Since $\frac{2k}{k-1}=2p$, \eqref{V.2} can  be recast in the form \eqref{A.1} with
\[
M=2,\qquad\gamma=\tfrac13,\qquad\beta=c\,\eps^{2p},\qquad
\Big(\frac{\eps}{\gamma\beta}\Big)^{\frac1{p-1}}
=C\eps^{(1-2p)(k-1)}=C\eps^{-(k+1)},\qquad t_0=C_0\eps .
\]
Moreover $h(0)\le C\delta^2$, since $\FP(0)\le C\norm{\partial_xb_{\rm in}}_{L^2}^2$
and $\norm{w_{\rm in}}_{L^2}\le\norm{u_{\rm in}}_{L^2}+\norm{v_{\rm in}}_{L^2}\le2\delta$. By
\eqref{A.2}, for $t\ge t_0=C_0 \eps$, we have, using Lemma \ref{lem:alpha},
\[
h(t)\le C\delta^2\Big(\frac{\eps}{t}\Big)^{k}
+C\eps^{-(k+1)}t^{-k}\cdot\eps\delta^2
\le C\delta^2(\eps t)^{-k}.
\]
If
$t\le t_0$, we use $h(t)\le h(0)\le C\delta^2$ (case $T<t_0$ of Lemma~\ref{lem:A.1}) and arrive at the same conclusion. The first desired inequality follows.

To obtain \eqref{U.2}, note that \eqref{V.2} gives $h'\le-\frac1{3\eps}\norm{u}_{L^2}^2$.
Integrating on $[t/2,t]$,
\[
\frac1{3\eps}\int_{t/2}^{t}\norm{u}_{L^2}^2\le h(t/2)\le C\delta^2\min\{1,(\eps t)^{-k}\}.
\qedhere
\]
\end{proof}

\begin{remark}
The decay is valid on the IPM time scale $t\gtrsim1/\eps$, as expected since
$v=O(\eps)$. 
\end{remark}

\section{Higher order estimates $k>2$}
\paragraph{Notation.} Let $k>2$. Set 
\[
\mathcal{E}(t):=\norm{b(t)}_{H^k}^2+\norm{u}_{H^k}^2+\norm{z(t)}_{H^{k-1}}^2,
\qquad
\mathcal{H}(t):=\norm{u(t)}_{H^k}^2+\norm{z(t)}_{H^{k-1}}^2,
\]
so that $\mathcal E_T(t)=\mathcal{E}(t)+\frac1\eps\int_0^t\mathcal{H}(s)\,ds$ and
\[
f_1(t):=\norm{\partial_x|D|^{-1}u_2(t)}_{H^2}^2,\qquad
f_2(t):=\norm{u_2(t)}_{H^2}^2,
\]
where $|D|=\Lambda$. Denote by $|D_1|,|D_2|$ the Fourier multipliers $|\xi_1|,|\xi_2|$. Recall that $u=\nabla^\perp\phi$,
$u_2=-\partial_x\phi$ and $\eps\,\partial_xb=\omega-z$.

\subsection*{Higher-regularity estimates with $k>2$.}
\begin{lemma}[Anisotropic commutators \ {\cite[Lemma 4.1]{BJPW2025}}]\label{lem:comm_D2}
Let $k>2$ and suppose that \eqref{Bootstrap:1} holds. Then
\[
\Big|\int_\D\big(|D_2|^k(u_2\,\partial_yb)-u_2\,|D_2|^k\partial_yb\big)\,|D_2|^kb\Big|
\le C\norm{\nabla u_2}_{L^\infty}\norm{b}_{H^k}^2+\frac{C\delta}{\eps}\,\mathcal{H}(t) ,
\]
and
\[
\Big|\int_\D\partial_xu_2\,\partial_yb\,\partial_x^3b\Big|
\le\frac{C\delta}{\eps}\Big(f_1+\norm{\partial_xz}_{L^2}^2\Big).
\]
\end{lemma}
\begin{proof}
    The proof follows \cite[Lemma 4.1]{BJPW2025} with $\theta$ replaced by $b$. Indeed, all the estimates in \cite[Lemma 4.1]{BJPW2025} based on the
relations $u=\nabla^\perp\phi$, $u_2=-\partial_x\phi$, such as
$\norm{\phi}_{\dot H^{k+1}}\le\norm{u}_{H^k}$, is unchanged. We avoid repeating them here. The only
modifications are the steps where \cite{BJPW2025} uses the IPM identity
$\partial_x b=-\Delta\psi$. In our setting, this identity is replaced by
$\eps\,\partial_xb=\omega-z$, so that, by Lemma \ref{lem:R1b},
\[
\norm{\partial_xb}_{H^{k-1}}\le\frac1\eps\big(\norm{u}_{H^k}+\norm{z}_{H^{k-1}}\big)
\le\frac1\eps \, \mathcal{H}^{1/2}.
\]
For the second estimate, we write
\begin{align*}
    \Big|\int_\D\partial_xu_2\,\partial_yb\,\partial_x^3b\Big| \le \Big|\int_\D|D|(\partial_xu_2\,\partial_yb)\,\partial_x^3|D|^{-1}b\Big|,
\end{align*}
where
\[
\norm{\partial_x^3|D|^{-1}b}_{L^2}
=\frac1\eps\norm{\partial_x^2|D|^{-1}(\omega-z)}_{L^2}
\le\frac1\eps\Big(f_1^{1/2}+\norm{\partial_xz}_{L^2}\Big),
\]
while the factor $\norm{|D|(\partial_xu_2\,\partial_yb)}_{L^2}\le C f_1^{1/2}\norm{b}_{H^k}$
is estimated exactly as in \cite{BJPW2025}. Young's inequality concludes the proof. 
\end{proof}
\begin{proposition}[$H^k$ estimates with $k>2$]\label{prop:energy_k2}
Let $k>2$. There exist $\eps_0,\delta_0>0$ and $C>0$ such that, if $\eps\le\eps_0$,
$\delta\le\delta_0$ and \eqref{Bootstrap:1} holds in $[0,T]$, then
\begin{equation}\label{eq:energy}
    \frac{\rm d}{\rm dt}\mathcal{E}+\frac1{2\eps}\mathcal{H}\le C\norm{\nabla u_2}_{L^\infty}\norm{b}_{H^k}^2
\qquad\text{in} \, [0,T].
\end{equation}
\end{proposition}
\begin{proof}
    We have
    \[
\frac12\frac{\rm d}{\rm dt}\Big(\norm{|D_i|^kb}_{L^2}^2+\norm{|D_i|^ku}_{L^2}^2\Big)
+\frac1\eps\norm{|D_i|^ku}_{L^2}^2
=-\big([|D_i|^k,u]\cdot\nabla b,|D_i|^kb\big)_{L^2}
-\big([|D_i|^k,u]\cdot\nabla u,|D_i|^ku\big)_{L^2}.
\]
We use the equivalence
$\norm{f}_{\dot H^k}^2\simeq\norm{|D_1|^kf}_{L^2}^2+\norm{|D_2|^kf}_{L^2}^2$
and estimate separately the $L^2$ and the $\dot H^k$ parts of $\mathcal E$. Since $k>2$, we use $\norm{\nabla u}_{L^\infty}\le C\norm{u}_{H^k}\le C\delta$
by \eqref{eq:bootstrap_pointwise}. Hence every term of the form
$\norm{\nabla u}_{L^\infty}\mathcal H(t)$ is bounded by $C\delta \mathcal{H}(t)$.

\smallskip
\noindent\emph{Step 1: $L^2$ estimates for $(b, u)$.} Taking the $L^2$ inner product of the first equation of \eqref{eq:in_system}
with $b$ and of the second with $u$, we get
\begin{align*}
\frac12\frac{\rm d}{\rm dt}\norm{b}_{L^2}^2-\int_\D u_2\,b
&=-\int_\D(u\cdot\nabla b)\,b,\\
\frac12\frac{\rm d}{\rm dt}\norm{u}_{L^2}^2+\frac1\eps\norm{u}_{L^2}^2+\int_\D u_2\,b
&=-\int_\D(u\cdot\nabla u)\cdot u-\int_\D\nabla p\cdot u .
\end{align*}
Since $\nabla\cdot u=0$, we immediately have
$\int_\D\nabla p\cdot u=-\int_\D p\,\nabla\cdot u=0$. Summing the two
identities, the linear terms cancel and
\begin{equation}\label{eq:est_bu_L2}
\frac12\frac{\rm d}{\rm dt}\big(\norm{b}_{L^2}^2+\norm{u}_{L^2}^2\big)+\frac1\eps\norm{u}_{L^2}^2=0 .
\end{equation}

\emph{Step 2: $L^2$ estimates for $z$}.
Taking the $L^2$ inner product of \eqref{eq:z} with $z$, the transport term
$(u\cdot\nabla z,z)_{L^2}$ vanishes and
\[
\frac12\frac{\rm d}{\rm dt}\norm{z}_{L^2}^2+\frac1\eps\norm{z}_{L^2}^2
=-\underbrace{\eps(\Rone^2z,z)_{L^2}}_{\rm I_1}
-\underbrace{\eps^2(\Rone^2\partial_xb,z)_{L^2}}_{\rm I_2}
+\underbrace{\eps(\partial_xu\cdot\nabla b,z)_{L^2}}_{\rm I_3}.
\]
We use the skew-symmetry $(\Rone f,g)_{L^2}=-(f,\Rone g)_{L^2}$ and
$\norm{\Rone f}_{L^2}\le\norm{f}_{L^2}$. Combined with Lemma~\ref{lem:R1b} and
H\"older's inequality, they give
\begin{align*}
|\rm I_1|&=\eps\norm{\Rone z}_{L^2}^2\le\eps\norm{z}_{L^2}^2,\\
|\rm I_2|&\le\eps^2\norm{\partial_xb}_{L^2}\norm{z}_{L^2}
\le\eps\big(\norm{u}_{H^1}+\norm{z}_{L^2}\big)\norm{z}_{L^2}
\le2\eps\big(\norm{u}_{H^k}^2+\norm{z}_{L^2}^2\big),\\
|\rm I_3|&\le\eps\norm{\partial_xu}_{L^\infty}\norm{\nabla b}_{L^2}\norm{z}_{L^2}
\le\eps\norm{\nabla u_2}_{L^\infty}\big(\norm{b}_{H^k}^2+\norm{z}_{L^2}^2\big),
\end{align*}
{since $\partial_xu=(-\partial_yu_2,\partial_xu_2)$.}
Therefore
\begin{equation}\label{eq:est_z_L2}
\frac12\frac{\rm d}{\rm dt}\norm{z}_{L^2}^2+\frac1\eps\norm{z}_{L^2}^2
\le3\eps\big(\norm{u}_{H^k}^2+\norm{z}_{L^2}^2\big)
+\eps\norm{\nabla u_2}_{L^\infty}\big(\norm{b}_{H^k}^2+\norm{z}_{L^2}^2\big).
\end{equation}

\smallskip
\noindent\emph{Step 3: $\dot H^k$ estimates for $(b,u)$.} We apply $|D_i|^k$,
$i=1,2$, to \eqref{eq:in_system}. Since $|D_i|^k$ is a symmetric Fourier multiplier,
three kinds of terms vanish:
\begin{itemize}
\item the pressure term;
\item the transport terms;
\item the linear terms $\mp(|D_i|^ku_2,|D_i|^kb)_{L^2}$, which balance one another.
\end{itemize}
Thus
\[
\frac12\frac{\rm d}{\rm dt}\Big(\norm{|D_i|^kb}_{L^2}^2+\norm{|D_i|^ku}_{L^2}^2\Big)
+\frac1\eps\norm{|D_i|^ku}_{L^2}^2
=-\big([|D_i|^k,u]\cdot\nabla b,|D_i|^kb\big)_{L^2}
-\big([|D_i|^k,u]\cdot\nabla u,|D_i|^ku\big)_{L^2}.
\]

\emph{The velocity commutator.} By the Kato--Ponce commutator estimate \cite{KP88}
\begin{equation}\label{eq:KP}
\norm{[\Lambda^s,a]\cdot\nabla f}_{L^2}\le C\big(\norm{\nabla a}_{L^\infty}\norm{f}_{\dot H^s}
+\norm{a}_{\dot H^s}\norm{\nabla f}_{L^\infty}\big).
\end{equation}
Under \eqref{Bootstrap:1} we have, on $[0,T]$,
\begin{equation}\label{eq:bootstrap_pointwise}
\norm{b}_{H^k}+\norm{u}_{H^k}+\norm{z}_{H^{k-1}}\le9\delta .
\end{equation}
Together, this term is bounded by
$C\norm{\nabla u}_{L^\infty}\norm{u}_{H^k}^2\le C\delta \mathcal H(t)$.

\emph{The buoyancy commutator, $i=1$.} We have
\[
\norm{[|D_1|^k,u]\cdot\nabla b}_{L^2}
\le C\big(\norm{u}_{H^k}\norm{\nabla b}_{L^\infty}+\norm{\nabla u}_{L^\infty}\norm{b}_{H^k}\big)
\le C\norm{u}_{H^k}\norm{b}_{H^k}.
\]
Moreover, by Lemma~\ref{lem:R1b},
\[
\norm{|D_1|^kb}_{L^2}\le\norm{\partial_xb}_{H^{k-1}}\le\eps^{-1}\mathcal{H}^{1/2}.
\]
Then, this contribution is bounded by
$C\eps^{-1}\norm{b}_{H^k}\norm{u}_{H^k}\mathcal{H}^{1/2}(t)\le C\delta\eps^{-1}\mathcal{H}(t)$.

\emph{The buoyancy commutator, $i=2$.} We split
\[
[|D_2|^k,u]\cdot\nabla b=[|D_2|^k,u_1]\,\partial_xb+[|D_2|^k,u_2]\,\partial_yb .
\]
For the first term, by \eqref{eq:KP} and $H^{k-1}\hookrightarrow L^\infty$
($k>2$),
\[
\norm{[|D_2|^k,u_1]\,\partial_xb}_{L^2}\le C\norm{u}_{H^k}\norm{\partial_xb}_{H^{k-1}}
\le C\eps^{-1}\norm{u}_{H^k}\mathcal{H}^{1/2}(t).
\]
Its contribution is bounded by $C\delta\eps^{-1}\mathcal H(t)$. The second term is
estimated by Lemma~\ref{lem:comm_D2}.
Summing over $i=1,2$, we obtain
\[
\frac12\frac{\rm d}{\rm dt}\Big(\norm{b}_{\dot H^k}^2+\norm{u}_{\dot H^k}^2\Big)
+\frac1\eps\norm{u}_{\dot H^k}^2
\le C\norm{\nabla u_2}_{L^\infty}\norm{b}_{H^k}^2+C\Big(\delta+\frac\delta\eps\Big)\mathcal{H}(t).
\]

\smallskip

\subsubsection{$\dot H^{k-1}$ energy estimates for $z$}
Applying $\Lambda^{k-1}$ to \eqref{eq:z} and writing the nonlinear terms with
commutators,
\begin{align*}
\partial_t\Lambda^{k-1}z+\frac1\eps\Lambda^{k-1}z+u\cdot\nabla\Lambda^{k-1}z
={}&-\eps\Rone^2\Lambda^{k-1}z-\eps^2\Rone^2\Lambda^{k-1}\partial_xb
+\eps\,\partial_xu\cdot\nabla\Lambda^{k-1}b\\
&-[\Lambda^{k-1},u]\cdot\nabla z+\eps[\Lambda^{k-1},\partial_xu]\cdot\nabla b .
\end{align*}
Taking the $L^2$ inner product with $\Lambda^{k-1}z$, the transport term
vanishes and
\begin{align*}
\frac12\frac{\rm d}{\rm dt}\norm{z}_{\dot H^{k-1}}^2+\frac1\eps\norm{z}_{\dot H^{k-1}}^2
={}&-\underbrace{\eps(\Rone^2\Lambda^{k-1}z,\Lambda^{k-1}z)_{L^2}}_{\rm I_1}
-\underbrace{\eps^2(\Rone^2\Lambda^{k-1}\partial_xb,\Lambda^{k-1}z)_{L^2}}_{\rm I_2}\\
&\quad 
+\underbrace{\eps(\Lambda^{k-1}(\partial_xu\cdot\nabla b),\Lambda^{k-1}z)_{L^2}}_{\rm I_3}-(\mathfrak C_1,\Lambda^{k-1}z)_{L^2},
\end{align*}
where
\begin{align}\label{eq:commC1}
\mathfrak C_1:=[\Lambda^{k-1},u]\cdot\nabla z.
\end{align}

\emph{The commutator $\mathfrak C_1$ in \eqref{eq:commC1}}. We apply Lemma \ref{lem:commutator} and obtain
\begin{align}
    |(\mathfrak C_1, \Lambda^{k-1} z)_{L^2(\mathcal{D})}| & \lesssim \|\omega\|_{H^{k-1}} \|z\|_{H^{k-1}}^2 \lesssim \delta \mathcal{H}(t). 
\end{align}

\emph{The term ${\rm I_3}$}. We do not split this term, and estimate
directly $\eps\big(\Lambda^{k-1}(\partial_xu\cdot\nabla b),\Lambda^{k-1}z\big)_{L^2}$.
By the fractional Leibniz rule and $H^{k-1}\hookrightarrow L^\infty$,
\[
\norm{\Lambda^{k-1}(\partial_xu\cdot\nabla b)}_{L^2}
\le C\big(\norm{\partial_xu}_{L^\infty}\norm{b}_{\dot H^k}+\norm{u}_{\dot H^k}\norm{\nabla b}_{L^\infty}\big)
\le C\norm{u}_{H^k}\norm{b}_{H^k}.
\]
This contribution is therefore bounded by $C\eps\delta \mathcal{H}(t)$.

\emph{The terms $\rm I_i, i=1, 2$.}
As in the $L^2$ case, using Lemma~\ref{lem:R1b},
\begin{align*}
|{\rm I_1}|&=\eps\norm{\Rone z}_{\dot H^{k-1}}^2\le\eps\norm{z}_{\dot H^{k-1}}^2,\\
|{\rm I_2}|&\le\eps^2\norm{\partial_xb}_{\dot H^{k-1}}\norm{z}_{\dot H^{k-1}}
\le\eps\big(\norm{u}_{\dot H^k}+\norm{z}_{\dot H^{k-1}}\big)\norm{z}_{\dot H^{k-1}}
\le2\eps\big(\norm{u}_{\dot H^k}^2+\norm{z}_{\dot H^{k-1}}^2\big).
\end{align*}

Altogether, we get
\[
\frac12\frac{\rm d}{\rm dt}\mathcal E+\frac1\eps \mathcal{H}
\le C\norm{\nabla u_2}_{L^\infty}\norm{b}_{H^k}^2+C\Big(\eps+\delta+\frac\delta\eps\Big)\mathcal{H} .
\]
Choosing $\eps_0,\delta_0$ such that $C(\eps^2+\eps\delta+\delta)\le\frac14$,
the last term is absorbed into the left-hand side.
\end{proof}

\begin{proposition}[Anisotropic energies \ {\cite[Proposition 4.3]{BJPW2025}}]\label{prop:aniso}
Let $k>2$ and \eqref{Bootstrap:1} hold on $[0,T]$, with $\eps\le\eps_0$ and $\delta\le\delta_0$ small enough. Let
\[
\begin{array}{ll}
H_1(t):=\norm{\partial_x^2b(t)}_{L^2}^2+\norm{\partial_xz(t)}_{L^2}^2,
&
H_2(t):=\norm{\partial_x\partial_yb(t)}_{L^2}^2+\norm{z(t)}_{H^1}^2
\\[4mm]
h(t):=\eps^{-1} \mathcal{H}(t)+\norm{\nabla u_2(t)}_{L^\infty},
&
\mathcal{H}(t):=\norm{u(t)}_{H^k}^2+\norm{z(t)}_{H^{k-1}}^2.
\end{array}
\]
There exist $c_1, C_1, c_2, C_2>0$, independent of $\eps$ and $\delta$, such that
\begin{align} \label{H_1}
\frac{\rm d}{\rm dt}H_1(t)&\le-\frac{ c_1}{\eps}\Big(f_1(t)+\norm{\partial_xz(t)}_{L^2}^2\Big)+C_1(h(t)\,H_1(t)
+ g_1(t)),\\ \label{H_2}
\frac{\rm d}{\rm dt}H_2(t)&\le-\frac{ c_2}{\eps}\Big(f_2(t)+\norm{z(t)}_{H^1}^2\Big)+C_2(h(t)\,H_2(t)
+g_2(t)),
\end{align}
where
\[
\begin{array}{ll}
f_1(t)=\|\partial_x|D|^{-1}u_2\|_{H^2}^2,
&
f_2(t)=\|u_2\|_{H^2}^2
\\[4mm]
g_1(t)={\varepsilon^{-1}}\|u_2\|_{L^2}^2,
&
g_2(t)=\delta\sqrt{f_1H_2} +\eps^{-1}\Big(
f_1+\|\partial_xz\|_{L^2}^2+\|u\|_{L^2}^2
\Big)
\end{array}
\]
\end{proposition}
\begin{proof}
\underline{\emph{Equation for $z$}.} Using $\eps^2\Rone^2\partial_xb=\eps\Rone^2(\omega-z)=\eps\,\partial_xu_2-\eps\Rone^2z$,
equation \eqref{eq:z} can be rewritten as
\begin{equation}\label{eq:z_simple}
\partial_tz+\frac{z}{\eps}+u\cdot\nabla z=-\eps\,\partial_xu_2+\eps\,\partial_xu\cdot\nabla b .
\end{equation}

\underline{\emph{Equations for the anisotropic derivatives of $b$}.} Applying $\partial_x^2$ and $\partial_x\partial_y$ to $\partial_t b+u\cdot\nabla b=u_2$:
\begin{align}
\partial_t\partial_x^2b+u\cdot\nabla\partial_x^2b
&=\partial_x^2u_2-\partial_x^2u\cdot\nabla b-2\,\partial_xu\cdot\nabla\partial_xb,\label{eq:dxxb}\\
\partial_t\partial_x\partial_yb+u\cdot\nabla\partial_x\partial_yb
&=\partial_x\partial_yu_2-\partial_x\partial_yu\cdot\nabla b-\partial_xu\cdot\nabla\partial_yb-\partial_yu\cdot\nabla\partial_xb.\label{eq:dxyb}
\end{align}

\underline{\emph{Equations for the derivatives of $z$}.} From \eqref{eq:z_simple}, for $j=1,2$:
\begin{align}
\partial_t\partial_xz+\frac{\partial_xz}{\eps}+u\cdot\nabla\partial_xz
&=-\eps\,\partial_x^2u_2+\eps\big(\partial_x^2u\cdot\nabla b+\partial_xu\cdot\nabla\partial_xb\big)-\partial_xu\cdot\nabla z,\label{eq:dxz}\\
\partial_t\partial_jz+\frac{\partial_jz}{\eps}+u\cdot\nabla\partial_jz
&=-\eps\,\partial_j\partial_xu_2+\eps\,\partial_j\big(\partial_xu\cdot\nabla b\big)-\partial_ju\cdot\nabla z.\label{eq:djz}
\end{align}

\underline{\emph{Energy identities}.} 
Since $u=\nabla^\perp\phi$, $\omega=\Delta\phi$ and $z=\omega-\eps\partial_xb$ we have
\begin{equation}\label{eq:id_aniso}
u_2=-\partial_x\phi,\qquad \Rone^2\omega=\partial_xu_2,\qquad
\eps\,\partial_xb=\Delta\phi-z,\qquad
\eps\,\partial_x^2b=-\Delta u_2-\partial_xz,
\end{equation}
and, by incompressibility, $\partial_xu=(-\partial_yu_2,\partial_xu_2)$.
Taking $L^2$ inner products (the transport terms vanish since $\nabla\cdot u=0$)
and using \eqref{eq:id_aniso} for the linear terms:
\begin{align*}
\frac12\frac{\rm d}{\rm dt}\norm{\partial_x^2b}_{L^2}^2
&=-\frac1\eps\norm{\nabla\partial_xu_2}_{L^2}^2-\frac1\eps\big(\partial_x^2u_2,\partial_xz\big)_{L^2}
-\big(\partial_x^2u\cdot\nabla b+2\,\partial_xu\cdot\nabla\partial_xb,\ \partial_x^2b\big)_{L^2},\\
\frac12\frac{\rm d}{\rm dt}\norm{\partial_x\partial_yb}_{L^2}^2
&=-\frac1\eps\norm{\nabla\partial_yu_2}_{L^2}^2-\frac1\eps\big(\partial_x\partial_yu_2,\partial_yz\big)_{L^2}\\
&\quad-\big(\partial_x\partial_yu\cdot\nabla b+\partial_xu\cdot\nabla\partial_yb+\partial_yu\cdot\nabla\partial_xb,\ \partial_x\partial_yb\big)_{L^2},\\
\frac12\frac{\rm d}{\rm dt}\norm{\partial_xz}_{L^2}^2+\frac1\eps\norm{\partial_xz}_{L^2}^2
&=-\eps\big(\partial_x^2u_2,\partial_xz\big)_{L^2}
+\eps\big(\partial_x^2u\cdot\nabla b+\partial_xu\cdot\nabla\partial_xb,\ \partial_xz\big)_{L^2}
-\big(\partial_xu\cdot\nabla z,\partial_xz\big)_{L^2},\\
\frac12\frac{\rm d}{\rm dt}\norm{z}_{\dot H^1}^2+\frac1\eps\norm{z}_{\dot H^1}^2
&=-\eps\big(\nabla\partial_xu_2,\nabla z\big)_{L^2}
+\eps\big(\nabla(\partial_xu\cdot\nabla b),\nabla z\big)_{L^2}
-\sum_{j=1}^2\big(\partial_ju\cdot\nabla z,\partial_jz\big)_{L^2},\\
\frac12\frac{\rm d}{\rm dt}\norm{z}_{L^2}^2+\frac1\eps\norm{z}_{L^2}^2
&=-\eps\big(\partial_xu_2,z\big)_{L^2}+\eps\big(\partial_xu\cdot\nabla b,z\big)_{L^2}.
\end{align*}

\underline{\emph{Estimates}}. In the H\"older exponents below we assume $2<k<3$; for $k\ge3$ it suffices to replace $k$ by some $k'\in(2,3)$ there. Consider the equation for $\norm{\partial_x^2 b}_{L^2}^2$. 
Using $\partial_x^{2} u=(-\partial_{xy} u_2, \partial_x^2 u_2)$, we estimate the terms in the equation of $\partial_x^2 b$.
Using 
\[\|\partial_x b\|_{L^\infty} \le \eps^{-1} (\|\omega\|_{L^\infty}+\|z\|_{L^\infty}) \le C \eps^{-1} \sqrt{\mathcal{H}(t)},\]
and $\norm{\partial_yb}_{L^\infty}\le C\delta$,
we have

\begin{align*}
    (i) \quad |(\partial_x^2 u \cdot \nabla b, \partial_x^2 b)_{L^2}| & \le \big(\|\partial_x b\|_{L^\infty}+\|\partial_yb\|_{L^\infty}\big) \|\nabla \partial_x u_2\|_{L^2} \|\partial_x^2 b\|_{L^2}\\
    & \lesssim \eps^{-1} \sqrt{\mathcal{H}}\,\|\nabla \partial_x u_2\|_{L^2} \sqrt{H_1}+\frac{\delta}{\eps}\|\nabla \partial_x u_2\|_{L^2}\big(\|\nabla \partial_x u_2\|_{L^2}+\|\partial_xz\|_{L^2}\big)\\
    & \le \frac{1}{8\eps}\norm{\nabla \partial_x u_2}_{L^2}^2+\frac{C}{\eps} \mathcal{H} H_1+\frac{C\delta}{\eps}\big(\norm{\nabla \partial_x u_2}_{L^2}^2+\norm{\partial_xz}_{L^2}^2\big); \\
    (ii) \quad |(\partial_x u_2 \times \partial_{xy} b, \partial_x^2 b)| & \le \|\nabla \partial_x b\|_{L^{\frac{2}{3-k}}}  \|\partial_x u_2\|_{L^{\frac{2}{k-2}}}\|\partial_x^2 b\|_{L^2}\\
    & \lesssim \|b\|_{H^k}  \|\partial_x u_2\|_{H^1}\|\partial_x^2 b\|_{L^2}\\
    & \lesssim \delta\sqrt{f_1}\,\eps^{-1}\big(\sqrt{f_1}+\norm{\partial_xz}_{L^2}\big)\lesssim\frac{\delta}{\eps}\big(f_1+\norm{\partial_xz}_{L^2}^2\big).
\end{align*}
The remaining terms, as well as the estimates for $\partial_t \partial_x z$, are similar and therefore we omit them. This gives the estimate of $H_1$. \\ \\
Now, using in addition $\partial_x \partial_y u=(-\partial_{y}^2 u_2, \partial_x \partial_y u_2)$, we estimate the terms in the equation of $\partial_x \partial_y b$:
\begin{align*}
    (iii) \quad \left|\frac1\varepsilon\big(\partial_x\partial_yu_2,\partial_yz\big)_{L^2}\right| & \le \frac1\varepsilon \|\partial_x\partial_yu_2\|_{L^2} \|\partial_yz\big\|_{L^2} \le \frac{1}{2\varepsilon}\|\nabla \partial_y u_2\|_{L^2}^2 + \frac{1}{2\varepsilon}\| z\|_{H^1}^2. \\
    (iv) \quad \left|\big(\partial_x\partial_yu\cdot\nabla b,\ \partial_x\partial_yb\big)_{L^2}\right|
    &\le \big(\|\partial_y^2u_2\|_{L^2} \|\partial_x b\|_{L^\infty}+\|\partial_x\partial_yu_2\|_{L^2} \|\partial_y b\|_{L^\infty}\big) \|\partial_x\partial_yb\|_{L^2}\\
    &\le \frac C\eps\sqrt{\mathcal H}\,\|\nabla \partial_y u_2\|_{L^2}\sqrt{H_2}+C\delta\sqrt{f_1H_2}\\
    &\le \frac{1}{8\varepsilon} \|\nabla \partial_y u_2\|_{L^2}^2 + \frac{C}{\varepsilon} \mathcal{H} H_2+C\delta\sqrt{f_1H_2}.
\end{align*}
In (iv) we used $\norm{\partial_x\partial_yu_2}_{L^2}\le\norm{\partial_x u_2}_{H^1}\le\sqrt{f_1}$.
For the last two terms,
\begin{align*}
    \partial_x u\cdot\nabla\partial_y b + \partial_y u \cdot\nabla\partial_x b & = (\partial_x u_1 + \partial_y u_2) \partial_x\partial_y b + \partial_x u_2 \partial_y^2 b + \partial_y u_1 \partial_x^2 b .
\end{align*}
Now, by the incompressibility and recalling the definition of $\omega= \partial_y u_1 - \partial_x u_2$ and $z=\omega - \varepsilon \partial_x b$, we can rewrite $\partial_y u_1 = z + \partial_x u_2 + \varepsilon \partial_x b$, so that 
\begin{align*}
    \partial_x u\cdot\nabla\partial_y b + \partial_y u \cdot\nabla\partial_x b & = \partial_x u_2 \partial_y^2 b + \partial_y u_1 \partial_x^2 b = \partial_x u_2 \partial_y^2 b + (z + \partial_x u_2 + \varepsilon \partial_x b) \partial_x^2 b.
\end{align*}
We get
\begin{align*}
    (v) \quad \left|\big(\partial_x u_2 \times \partial_y^2 b, \partial_x \partial_y b \big)_{L^2} \right|
    &\le  \|\partial_x u_2 \partial_y^2 b\|_{L^2} \|\partial_x\partial_yb\|_{L^2}\\
    & \lesssim \|\partial_x u_2\|_{L^{\frac{2}{k-2}}} \|\nabla \partial_y b\|_{L^{\frac{2}{3-k}}} \|\partial_x\partial_y b\|_{L^2}\\
    & \lesssim \|\partial_x u_2\|_{H^1} \|b\|_{H^k} \|\partial_x\partial_y b\|_{L^2}\\
    & \lesssim \delta \sqrt{f_1 H_2}. \\
    (vi) \quad \left|\big(z \times \partial_x^2 b, \partial_x \partial_y b \big)_{L^2} \right|
    &\le  \|z \partial_x^2 b\|_{L^2} \|\partial_x\partial_yb\|_{L^2}\\
    & \lesssim \|z\|_{L^{\frac{2}{k-2}}} \|\nabla \partial_x b\|_{L^{\frac{2}{3-k}}} \|\partial_x\partial_y b\|_{L^2}.
\end{align*}
Here, we estimate
\begin{align*}
    \|\nabla \partial_x b\|_{L^{\frac{2}{3-k}}} \lesssim \|\partial_x b \|_{H^{k-1}} \lesssim \eps^{-1} \sqrt{\mathcal{H}}.
\end{align*}
This gives, since $\|z\|_{L^{\frac{2}{k-2}}}\lesssim\|z\|_{H^1}$,
\begin{align*}
    (vi) & \lesssim \eps^{-1} \sqrt{\mathcal{H}}\, \norm{z}_{H^1}\sqrt{H_2} \le \frac{1}{8\eps}\norm{z}_{H^1}^2+\frac{C}{\eps}\mathcal{H}H_2 \le\frac{1}{8\eps}\norm{z}_{H^1}^2+ h H_2.
\end{align*}
The remaining terms are similar. Moreover, the following estimates are needed to bound $\|z\|_{\dot H^{1}}$:
\begin{align*}
    (vii) \quad \varepsilon \left| \big(\nabla\partial_xu_2,\nabla z\big)_{L^2} \right|
    &\le  \frac{\varepsilon}{2}\|\nabla \partial_x u_2\|_{L^2}^2 +  \frac{\varepsilon}{2}\|z\|_{H^1}^2\\
    (viii) \quad \varepsilon \left| \big(\nabla(\partial_xu \cdot \nabla b), \nabla z\big)_{L^2} \right|
    &\le  \varepsilon \left| \big(\nabla \partial_x u \cdot \nabla b, \nabla z\big)_{L^2} \right| + \varepsilon \left| \big(\partial_xu \cdot \nabla^2 b, \nabla z\big)_{L^2} \right|\\
    &\lesssim  \varepsilon \|\nabla^2 u_2\|_{L^2} \|\nabla b\|_{L^\infty}  \|\nabla z\|_{L^2} + \varepsilon \|\partial_x u\|_{L^{\frac{2}{k-2}}} \|\nabla^2  b\|_{L^{\frac{2}{3-k}}} \|\nabla z\|_{L^2}\\
    & \lesssim \varepsilon\sqrt{f_2}\,\delta\,\|z\|_{H^1} + \varepsilon\|\partial_xu\|_{H^1}\, \delta\, \|z\|_{H^1}\lesssim\eps\delta\big(f_2+\norm{z}_{H^1}^2\big),\\
    (ix) \quad \sum_{j=1}^2\left| \big(\partial_{j} u \cdot \nabla z, \partial_{j} z\big)_{L^2} \right|
    &\le \|\nabla u\|_{L^\infty} \|\nabla z\|_{L^2}^2\le C\delta\norm{z}_{H^1}^2.
\end{align*}
In (viii)--(ix) we used $\norm{\nabla b}_{L^\infty}+\norm{\nabla u}_{L^\infty}\le C\delta$ and $\norm{\partial_xu}_{H^1}\le\norm{u_2}_{H^2}$. The remaining terms are similar and therefore we omit them. This gives the estimate of $H_2$.
\end{proof}

\subsection{$H^2$ decay and gradient control}
\label{sec:H2}
\begin{proposition}\label{prop:H2_decay}
Let $k>2$. There exist $\delta_0>0$ and $C>0$, independent of $T$ and $\eps\in(0,\eps_0]$, such that if \eqref{Bootstrap:1} holds on $[0,T]$ with $\delta\le\delta_0$, then for every $t\in(0,T]$
\begin{equation}
    \frac1t\int_{t/2}^t\Big(\norm{u(s)}_{H^2}^2 + \norm{z(s)}_{H^1}^2 + \eps s\,\norm{u_2(s)}_{H^2}^2 + \eps s\,\norm{z(s)}_{H^1}^2\Big)\,ds
\le C\,\eps^2\delta^2\,(\eps t)^{-(k-1)} .
\end{equation}
In particular, for every $t\in(0,T]$,
\begin{equation}\label{est H2}
\frac1t\int_{t/2}^tf_1\le C\,\eps^2\delta^2(\eps t)^{-(k+1)},\qquad
\frac1t\int_{t/2}^tf_2\le C\,\eps^2\delta^2(\eps t)^{-k}.
\end{equation}
\end{proposition}
\begin{proof}
Towards a contradiction, let $T_*>0$ be the first time such that
\begin{equation}\label{T*}
    \frac{1}{T_*}\int_{T_*/2}^{T_*}\Big(\norm{u(s)}_{H^2}^2 + \norm{z(s)}_{H^1}^2 +\eps s\,\norm{u_2(s)}_{H^2}^2 + \eps s\,\norm{z(s)}_{H^1}^2\Big)\,ds = M\,\eps^2\delta^2\,(\eps T_*)^{-(k-1)},
\end{equation}
for some large $1\ll M \ll 1/\delta_0$, so that
\begin{equation}\label{H1_t_T*}
    \frac1t\int_{t/2}^t\Big(\norm{u(s)}_{H^2}^2 + \norm{z(s)}_{H^1}^2+\eps s\,\norm{u_2(s)}_{H^2}^2 + \eps s\,\norm{z(s)}_{H^1}^2\Big)\,ds
\le \frac{M\,\eps^2\delta^2}{(\eps t)^{(k-1)}}\quad \text{for}\; t\in [0,T_*] .
\end{equation}
We will first apply Lemma \ref{lem:avg_gronwall} to \eqref{H_1}. To do so,
\begin{align*}
\frac2t \int_{t/2}^tH_1(s)\;ds &= \frac2t\int_{t/2}^t\norm{\partial_x^2b(s)}_{L^2}^2+\norm{\partial_xz(s)}_{L^2}^2\;ds\\
&\le \frac{2}{ \varepsilon^2 t}\int_{t/2}^t\norm{\Delta u_2(s)}_{L^2}^2 \;ds + \frac{2}{t} \Big(\frac{1}{\varepsilon^2}+1\Big)\int_{t/2}^t \norm{\partial_xz(s)}_{L^2}^2\;ds,
\end{align*}
where we used $\varepsilon \partial_x^2 b = -\Delta u_2 - \partial_x z$. So, 
\begin{align} 
    \frac{2}{ \varepsilon^2 t}\int_{t/2}^t\norm{\Delta u_2(s)}_{L^2}^2 \;ds & \le \frac{2}{ \varepsilon^2 t}\int_{t/2}^t\norm{u_2(s)}_{H^2}^2 \;ds \le 2M\delta^2 (\varepsilon t)^{-k}, \\ \label{d.r. z}
    \frac{2}{ \varepsilon^2 t}\int_{t/2}^t\norm{\partial_x z(s)}_{L^2}^2 \;ds & \le \frac{2}{ \varepsilon^2 t}\int_{t/2}^t\norm{z(s)}_{H^1}^2 \;ds \le 2M\delta^2 (\varepsilon t)^{-k},
\end{align}
where the last inequality for both lines is due to \eqref{H1_t_T*}. So, the decay rates for $H_1$ and $g_1$ are:
\begin{align} \label{d.r. H1}
    \frac2t \int_{t/2}^tH_1(s)\;ds & \le 2M\delta^2 (\varepsilon t)^{-k},\quad \text{for}\; t\in [0,T_*] \\ \label{d.r. u_2}
    \frac{2}{t} \int_{t/2}^t g_1(s)\;ds & = \frac{2}{t} \int_{t/2}^t \frac{C}{\varepsilon}\|u_2(s)\|_{L^2}^2\;ds \le \frac{2C\delta^2 \eps}{(\eps t)^{k+1}},\quad \text{for} \; t\in [0,T_*],
\end{align}
where the last inequality in the second line is due to Proposition \ref{prop:L2_decay}. Moreover, we have the following estimate:
\begin{equation}\label{h}
    \int_{0}^{T_*} h(s)\;ds \le C(1+M^{1/2})\delta \ll 1,
\end{equation}
for $0 \le \delta < \delta_0$ small, depending on $C$ and $M$. Indeed,
\[h(t)\simeq \frac{\mathcal H(t)}{\eps}+\|\nabla u_2(t)\|_{L^\infty},\]
where
$\int_0^{T_*}\frac C\eps\mathcal H\le C\delta^2$ by \eqref{Bootstrap:1}. Next, from the bootstrap assumption \eqref{Bootstrap:1} and \eqref{H1_t_T*}, for $t\in(0,T_*]$ we have
\[
\frac1t\int_{t/2}^t \|u(s)\|_{H^k}^2\,ds
\le \frac{8\varepsilon^2\delta^2}{\varepsilon t}\qquad \text{and}\qquad \frac1t\int_{t/2}^t \|u_2(s)\|_{H^2}^2\,ds
\le \frac{2M\varepsilon^2\delta^2}{(\varepsilon t)^{k}}.
\]
The first inequality follows from $\int_0^{T}\norm{u}_{H^k}^2\le8\eps\delta^2$; the second one follows from \eqref{H1_t_T*}:
\begin{align*}
     \frac1t\int_{t/2}^t \|u_2\|_{H^2}^2\,ds = \frac1t \int_{t/2}^t \eps s\norm{u_2}_{H^2}^2 \, \frac{ds}{\eps s} \le \frac{2}{\eps t}\cdot\frac1t \int_{t/2}^t \eps s\norm{u_2}_{H^2}^2 \, ds \le \frac{2M\varepsilon^2\delta^2}{(\varepsilon t)^{k}}.
\end{align*}
Let $0<\eta<k-2$ and $\theta:=\frac{k-2-\eta}{k-2}\in(0,1)$, so that $2+\eta=2\theta+k(1-\theta)$. By the embedding $H^{1+\eta}\hookrightarrow L^\infty$, interpolation and H\"older's inequality,
\begin{align*}
    \frac 1 t \int_{t/2}^t \|\nabla u_2(s)\|_{L^\infty} \, ds & \le \frac{C_\eta}{t} \int_{t/2}^t \|u_2(s)\|_{H^{2}}^\theta  \|u(s)\|_{H^{k}}^{1-\theta} \,  ds\\
    &\le C_\eta \left(\frac 1 t \int_{t/2}^t \|u_2(s)\|_{H^2}^2\;ds\right)^{\frac{\theta}{2}}  \left(\frac 1 t \int_{t/2}^t \|u(s)\|_{H^k}^2\;ds\right)^{\frac{1-\theta}{2}}\\
    & \le C_\eta M^{\frac\theta 2} \delta\, \eps\, (\eps t)^{-n},\qquad n:=\frac{\theta(k-1)+1}{2}=\frac{k(k-2)-\eta(k-1)}{2(k-2)} .
\end{align*}
Since $k>2$, we fix $\eta=\eta(k)\in\big(0,\frac{(k-2)^2}{k-1}\big)$, so that $n>1$.

\noindent\underline{\emph{Interval $[0,1/\eps]$.}} By $H^k\hookrightarrow W^{1,\infty}$ ($k>2$), the Cauchy-Schwarz inequality and \eqref{Bootstrap:1}, recalling that $\int_0^T \|u(s)\|_{H^{k}}^2 \, ds \le 8\eps\delta^2$, we have
\[
\int_0^{1/\eps}\|\nabla u_2(s)\|_{L^\infty}\,ds\le C\int_0^{1/\eps}\|u(s)\|_{H^k}\,ds\le C\eps^{-1/2}\Big(\int_0^{T}\|u(s)\|_{H^k}^2\,ds\Big)^{1/2}\le C\delta .
\]
\noindent\underline{\emph{Interval $[1/\eps,T_*]$.}}
Since $k>2$, we can choose $\eta=\eta(k)$ small enough, such that
\[
n=\frac{\theta(k-1)+1}{2}=\frac{k(k-2-\eta)+\eta}{2(k-2)}>1 .
\]
Writing $\eps(\eps t)^{-n}=\eps^{1-n}t^{-n}$, the averaged bound above reads
\[
\frac 1 t \int_{t/2}^t \|\nabla u_2(s)\|_{L^\infty} \, ds  \le A\,t^{-n},\qquad A:=C_\eta  M^{\frac\theta 2} \delta\, \eps^{1-n},\qquad t\in(0,T_*].
\]
Hence, for every $t_1\in[1/\eps,T_*]$, Lemma~\ref{lem:dyadic} gives
\begin{equation}\label{eq:tail_nabla_u2}
\int_{t_1}^{T_*} \|\nabla u_2(s)\|_{L^\infty} \, ds  \le C_n A\,t_1^{1-n}= C_\eta  M^{\frac\theta 2} \delta\, (\eps t_1)^{1-n}
= C_\eta  M^{\frac\theta 2} \delta\, (\eps t_1)^{\frac{1-\theta(k-1)}{2}} .
\end{equation}
Since $n>1$, the right-hand side decays as $t_1\to\infty$. In particular, choosing $t_1=1/\eps$,
\[
\int_{1/\eps}^{T_*} \|\nabla u_2(s)\|_{L^\infty} \, ds  \le C  M^{\frac\theta 2} \delta .
\]
Altogether, since $\theta<1$ and $M\ge1$, $\int_0^{T_*}\|\nabla u_2\|_{L^\infty}\le C(1+M^{1/2})\delta$, which proves \eqref{h}.

Now, applying Lemma \ref{lem:avg_gronwall} to \eqref{H_1} with the estimates in \eqref{d.r. H1} and \eqref{d.r. u_2}, we obtain 
\begin{equation}\label{d.r. f_1}
\frac2t\int_{t/2}^tf_1(s)\; ds\le 2MC\,{\eps^2}\delta^2(\eps t)^{-(k+1)} \quad \text{for}\; t\in [0,T_*].
\end{equation}
Indeed, the hypotheses \eqref{d.r. H1} \eqref{d.r. u_2} of Lemma \ref{lem:avg_gronwall} are satisfied with $n=k$ and $A=CM\delta^2\eps^{-k}$. Since the dissipation in \eqref{H_1} is $\frac {c_1}\eps f_1$, the lemma gives \eqref{d.r. f_1} after multiplying by $\frac \eps {c_1}$.
Next, we consider $H_2$. From $\varepsilon \partial_x \partial_y b = \Delta u_1 - \partial_y z$, we have 
\begin{equation*}
    H_2(s)= \|\partial_x \partial_y b(s)\|_{L^2}^2 + \|z(s)\|_{H^1}^2 \lesssim \frac{1}{\varepsilon^{2}} \|u_1\|_{H^2}^2 + \Big( \frac{1}{\varepsilon^{2}} + 1 \Big) \|z\|_{H^1}^2.
\end{equation*}
In particular, by interpolation between $L^2$ and $H^k$,
\begin{equation*}
    \frac{1}{\varepsilon^{2}} \|u_1\|_{H^2}^2 \lesssim  \frac{1}{\varepsilon^{2}} \Big(\|u\|_{L^2}^2\Big)^{\frac{k-2}{k}} \Big( \|u\|_{H^k}^2\Big)^{\frac{2}{k}}.
\end{equation*}
Thus, we have
\begin{align*} 
    \frac{2}{\varepsilon^2 t}\int_{t/2}^t\norm{ u_1(s)}_{H^2}^2 \;ds & \lesssim \frac{2}{\varepsilon^2 t}\int_{t/2}^t \Big(\|u\|_{L^2}^2\Big)^{\frac{k-2}{k}} \Big( \|u\|_{H^k}^2\Big)^{\frac{2}{k}} \;ds  \\ 
    & \lesssim \frac{1}{\varepsilon^2} \Big( \frac{2}{t}\int_{t/2}^t \|u\|_{L^2}^2 \;ds \Big)^{\frac{k-2}{k}} \Big(\frac{2}{t}\int_{t/2}^t \|u\|_{H^k}^2 \;ds \Big)^{\frac{2}{k}}\\ 
    & \lesssim \frac{1}{\varepsilon^2} \Big( \frac{2C\delta^2\varepsilon^2}{(\varepsilon t)^{k+1}}\Big)^{\frac{k-2}{k}} \Big(\frac{2\delta^2\varepsilon^2}{\varepsilon t} \Big)^{\frac{2}{k}}\\ 
     & \lesssim \frac{C\delta^2}{(\varepsilon t)^{k-1}},
\end{align*}
where the second last inequality is due to Proposition \ref{prop:L2_decay} and \eqref{Bootstrap:1}. 
Now we estimate the $z$ term in $H_2$ without using \eqref{H1_t_T*}, we rather use the equation of $z$. We have
\[
\frac12\frac{\rm d}{\rm dt}\|z\|_{H^1}^{2}+\frac1\eps \|z\|_{H^1}^{2}
=-\eps\big(\partial_xu_2,z\big)_{H^1}+\eps\big(\partial_xu\cdot\nabla b,z\big)_{H^1}
-\sum_{j=1}^2\big(\partial_ju\cdot\nabla z,\partial_jz\big)_{L^2}.
\]
By $\norm{\partial_xu_2}_{H^1}^2\le f_2$, $\norm{\partial_xu\cdot\nabla b}_{H^1}\|z\|_{H^1}\le C\norm{u_2}_{H^2}\norm{b}_{H^k}\|z\|_{H^1}$ and $\norm{\nabla u}_{L^\infty}\le C\delta$, Young's inequali\-ty (as for the term $\eps |(\partial_x u_2, z)_{H^1}| \le \eps^3 \|\partial_x u_2\|_{H^1}^2 + \frac{1}{4\eps}\|z\|_{H^1}^2)$ gives
\[
\frac{\rm d}{\rm dt}\norm{z}_{H^1}^2+\frac1{2\eps}\norm{z}_{H^1}^2\le C\eps^3f_2 .
\]
Duhamel's formula gives \[\|z(\tau)\|_{H^1}^2\le e^{-\tau/(2\eps)}\|z(0)\|_{H^1}^2+C\eps^3\int_0^\tau e^{-(\tau-s)/(2\eps)}f_2(s)\,ds, \]with $\|z(0)\|_{H^1}^2\le C\delta^2$. We average over $\tau\in[t/2,t]$ and split the integral at $s=t/4$. 

For $s\le t/4$, $e^{-(\tau-s)/(2\eps)}\le e^{-t/(8\eps)}$ and $\int_0^{T}f_2\le\int_0^T\norm{u}_{H^k}^2\le8\eps\delta^2$. For $s\ge t/4$, $\int_s^\infty e^{-(\tau-s)/(2\eps)}d\tau=2\eps$. Using the boostrap hypothesis on $[t/4,t]$, we obtain
\begin{align*}
\frac2t\int_{t/2}^t\|z\|_{H^1}^2\,d\tau &\le C\delta^2e^{-t/(8\eps)}+C\eps^4\,\frac2t\int_{t/4}^tf_2\,ds
\le C\delta^2e^{-t/(8\eps)}+CM\eps^6\delta^2\min\Big\{(\eps t)^{-(k-1)},(\eps t)^{-k}\Big\}. 
\end{align*}
This yields
\begin{equation}\label{d.r. z noM}
\frac2t\int_{t/2}^t\norm{z(s)}_{H^1}^2\,ds\le C\big(1+M\eps^4\big)\,\eps^2\delta^2\min\Big\{(\eps t)^{-(k-1)},(\eps t)^{-k}\Big\},\qquad t\in(0,T_*].
\end{equation}
This implies, choosing $\eps_0$ such that $M\eps_0^4\le1$,
\begin{equation}\label{d.r. H_2}
    \frac{2}{t}\int_{t/2}^tH_2(s) \;ds \le \frac{C\delta^2}{(\varepsilon t)^{k-1}},\qquad\text{with $C$ independent of $M$.}
\end{equation}
{The interpolation above holds with $u_1$ replaced by $u_2$ or $u$, yielding
\begin{equation}\label{d.r. u H2}
\frac{1}{t}\int_{t/2}^t\norm{u(s)}_{H^2}^2\,ds\le C\,\eps^2\delta^2(\eps t)^{-(k-1)} .
\end{equation}
Since $\eps\,\partial_x^2b=-\Delta u_2-\partial_xz$, \eqref{d.r. u H2} and \eqref{d.r. z noM} also give $\frac2t\int_{t/2}^tH_1\le C\delta^2(\eps t)^{-(k-1)}$. Together with $\frac2t\int_{t/2}^tg_1\le C\eps\delta^2(\eps t)^{-k}$, which follows from \eqref{d.r. u_2} since $k>1$, we can apply Lemma~\ref{lem:avg_gronwall} to \eqref{H_1} again, now with $n=k-1$ and $A=C\delta^2\eps^{-(k-1)}$. This gives
\begin{equation}\label{d.r. f_1 noM}
\frac2t\int_{t/2}^t\Big(f_1(s)+\norm{\partial_xz(s)}_{L^2}^2\Big)\,ds\le C\eps^2\delta^2(\eps t)^{-k},
\end{equation}
with $C$ independent of $M$.}
For $g_2$, we have 
\begin{equation*}
    \frac{2}{t}\int_{t/2}^t g_2(s) \;ds \le \frac{2}{t}\int_{t/2}^tC\delta\sqrt{f_1(s) H_2(s)}\;ds +  \frac{2}{t} \int_{t/2}^t \frac{C}{\varepsilon}\Big(f_1(s) + \|\partial_xz(s)\|_{L^2}^2 +\|u(s)\|_{L^2}^2\Big)\;ds.
\end{equation*}
Then,
\begin{align*}
    \delta\frac{2}{t}\int_{t/2}^t \sqrt{f_1(s)} \sqrt{H_2(s)}\;ds & \lesssim  \delta \Big( \frac{2}{t}\int_{t/2}^t f_1(s) \;ds \Big)^{1/2} \Big(\frac{2}{t}\int_{t/2}^t H_2(s) \;ds \Big)^{1/2}\\ 
    & \lesssim \delta \Big( \frac{M\delta^2\varepsilon^2}{(\varepsilon t)^{k+1}}\Big)^{1/2} \Big(\frac{\delta^2}{(\varepsilon t)^{k-1}} \Big)^{1/2}\\ 
     & \lesssim \frac{M^{1/2}\delta^3{\eps}}{(\varepsilon t)^{k}},
\end{align*}
where the second inequality follows from \eqref{d.r. H_2}, \eqref{d.r. f_1} and
\begin{align*}
    \frac{2}{t}\int_{t/2}^t \frac{C}{\varepsilon}\Big(f_1(s) + \|\partial_xz(s)\|_{L^2}^2 +\|u(s)\|_{L^2}^2\Big)\;ds &\lesssim \frac{\delta^2 \varepsilon}{(\varepsilon t)^{k}},
\end{align*}
where the inequality follows from  \eqref{d.r. f_1 noM} and Proposition \ref{prop:L2_decay}. So, we have
\begin{equation} \label{d.r. g_2}
    \frac{2}{t}\int_{t/2}^t g_2(s) \;ds  \le \frac{C\delta^2\eps}{(\varepsilon t)^{k}},
\end{equation}
where $C>0$ is independent of $M$ (we choose $\delta_0$ such that $M^{1/2}\delta_0\le1$).
Applying Lemma \ref{lem:avg_gronwall} to \eqref{H_2} with
the estimates in \eqref{h}, \eqref{d.r. H_2} and \eqref{d.r. g_2} with $n=k-1$ and $A=C\delta^2\eps^{-(k-1)}$, we obtain 
\begin{equation}\label{d.r. f_2}
\frac2t\int_{t/2}^t\Big(f_2(s)+\norm{z(s)}_{H^1}^2\Big)\; ds \le C\,\eps^2\delta^2(\eps t)^{-k}.
\end{equation}
We combine this estimate with \eqref{d.r. u H2}, \eqref{d.r. z noM} and \eqref{T*}. Now, recalling
\begin{equation*}
    \frac{1}{T_*}\int_{T_*/2}^{T_*}\Big(\norm{u(s)}_{H^2}^2 + \norm{z(s)}_{H^1}^2 +\eps s\,\norm{u_2(s)}_{H^2}^2 + \eps s\,\norm{z(s)}_{H^1}^2\Big)\,ds = M\,\eps^2\delta^2\,(\eps T_*)^{-(k-1)},
\end{equation*}
we obtain, using $\eps s\le\eps T_*$,
\begin{equation*}
    \frac{M\,\eps^2\delta^2}{(\eps T_*)^{(k-1)}} \le \frac{C\eps^2\delta^2}{(\eps T_*)^{k-1}}+\frac{\eps T_*}{2}\,\frac{C\eps^2\delta^2}{(\eps T_*)^{k}}\le \frac{C\delta^2\eps^2}{(\varepsilon T_*)^{k-1}},
\end{equation*}
{where the first term comes from \eqref{d.r. u H2} and \eqref{d.r. z noM}, and the second from \eqref{d.r. f_2}. Now $C$ is fixed and does not depend on $M$: we first choose $M\gg C$, and then $\eps_0\le M^{-1/4}$ and $\delta_0$ with $M^{1/2}\delta_0\le1$. This leads to a contradiction. Hence \eqref{H1_t_T*} holds on $[0,T]$, and the bounds on $f_1$ and $f_2$ follow from \eqref{d.r. f_1} and \eqref{d.r. f_2}.}

\end{proof}
\begin{corollary}[Gradient control with  $k>2$]\label{cor:GC_k2}
Under the assumptions of Proposition~\ref{prop:H2_decay},
\[
\int_0^T\norm{\nabla u_2(s)}_{L^\infty}\,ds\le C\,\delta ,
\]
with $C=C(k)$ independent of $T$ and $\eps\in(0,\eps_0]$.
\end{corollary}
{\begin{proof}
Let $0<\eta<k-2$ and $\theta:=\frac{k-2-\eta}{k-2}\in(0,1)$, so that $2+\eta=2\theta+k(1-\theta)$. By the embedding $H^{1+\eta}\hookrightarrow L^\infty$ and interpolation between $H^2$ and $H^k$, we get
\[
\|\nabla u_2(t)\|_{L^{\infty}}
\le C_\eta \|u_2(t)\|_{H^{2+\eta}}
\le C_\eta \|u_2(t)\|_{H^2}^{\theta}\|u(t)\|_{H^k}^{1-\theta}.
\]
Now, from the bootstrap assumption \eqref{Bootstrap:1} and Proposition \ref{prop:H2_decay} we have
\[
\frac1t\int_{t/2}^t \|u(s)\|_{H^k}^2\,ds
\le \frac{8\varepsilon^2\delta^2}{\varepsilon t}\qquad \text{and}\qquad \frac1t\int_{t/2}^t \|u_2(s)\|_{H^2}^2\,ds
\le \frac{C\varepsilon^2\delta^2}{(\varepsilon t)^{k}}.
\]
The first inequality follows from $\int_0^{T}\norm{u}_{H^k}^2\le8\eps\delta^2$ and the second one follows from \eqref{est H2}.
Combining these estimates and applying H\"older's inequality, we obtain:
\begin{align*}
    \frac 1 t \int_{t/2}^t \|\nabla u_2(s)\|_{L^\infty} \, ds & \le \frac{C_\eta}{t} \int_{t/2}^t \|u_2(s)\|_{H^{2}}^\theta  \|u(s)\|_{H^{k}}^{1-\theta} \,  ds\\
    &\le C_\eta \left(\frac 1 t \int_{t/2}^t \|u_2(s)\|_{H^2}^2\;ds\right)^{\frac{\theta}{2}}  \left(\frac 1 t \int_{t/2}^t \|u(s)\|_{H^k}^2\;ds\right)^{\frac{1-\theta}{2}}\\
    &\le C_\eta \Big(\frac{\varepsilon^2 \delta^2}{(\varepsilon t)^k}\Big)^{\theta/2} \Big(\frac{\varepsilon^2 \delta^2}{\varepsilon t}\Big)^{(1-\theta)/2} \\
    & \le C_\eta \delta\, \eps\, (\eps t)^{-n},
\end{align*}
where
\begin{equation*}
    n:=\frac{\theta(k-1)+1}{2}=\frac{k(k-2)-\eta(k-1)}{2(k-2)} .
\end{equation*}
Since $k>2$, we fix $\eta=\eta(k)\in\big(0,\frac{(k-2)^2}{k-1}\big)$, so that $n>1$ and we distinguish between two cases, splitting the interval $[0,T]$ at $t=1/\varepsilon$.\\ \\
\noindent\underline{\emph{Interval $[0,1/\eps]$.}} By $H^k\hookrightarrow W^{1,\infty}$ ($k>2$), the Cauchy--Schwarz inequality and \eqref{Bootstrap:1},
\[
\int_0^{1/\eps}\|\nabla u_2(s)\|_{L^\infty}\,ds\le C\int_0^{1/\eps}\|u(s)\|_{H^k}\,ds\le C\eps^{-1/2}\Big(\int_0^{T}\|u(s)\|_{H^k}^2\,ds\Big)^{1/2}\le C\delta .
\]
\noindent\underline{\emph{Interval $[1/\eps,T]$.}}
Since $k>2$, we can choose $\eta=\eta(k)$ small enough, such that
\[
n=\frac{\theta(k-1)+1}{2}=\frac{k(k-2-\eta)+\eta}{2(k-2)}>1 .
\]
Writing $\eps(\eps t)^{-n}=\eps^{1-n}t^{-n}$, the averaged bound above reads
\[
\frac 1 t \int_{t/2}^t \|\nabla u_2(s)\|_{L^\infty} \, ds  \le A\,t^{-n},\qquad A:=C_\eta \delta\, \eps^{1-n},\qquad t\in(0,T].
\]
Hence, for every $t_1\in[1/\eps,T]$, Lemma~\ref{lem:dyadic} gives
\begin{equation}\label{eq:tail_nabla_u2_cor}
\int_{t_1}^{T} \|\nabla u_2(s)\|_{L^\infty} \, ds  \le C_n A\,t_1^{1-n}= C_\eta  \delta\, (\eps t_1)^{1-n}
= C_\eta  \delta\, (\eps t_1)^{\frac{1-\theta(k-1)}{2}} .
\end{equation}
Since $n>1$, the right-hand side decays as $t_1\to\infty$. In particular, choosing $t_1=1/\eps$,
\[
\int_{1/\eps}^{T} \|\nabla u_2(s)\|_{L^\infty} \, ds  \le C \delta,
\]
and this concludes the proof.
\end{proof}}

\begin{theorem}[Main result for $k>2$]\label{thm:main_k2}
Let $k>2$. There exist $\eps_0,\delta_0>0$ such that, for every $\eps\le\eps_0$ and
$\delta\le\delta_0$, if $\mathcal E_T(0)\le\delta^2$, the solution to
\eqref{eq:in_system} is global and, for every $t\ge0$,
\[
\mathcal E_T(t)\le4\delta^2,\qquad
\int_0^\infty\norm{\nabla u_2}_{L^\infty}\,d\tau\le C\,\delta .
\]
Moreover, \eqref{U.1}--\eqref{U.2} and the estimates of
Proposition~\ref{prop:H2_decay} hold for every $t>0$. Finally, $b(t)$ converges strongly to $b^*_{\rm in}$, with
\begin{equation*}
    \|b(t)-b^*_{\rm in}\|_{L^2(\D)} \le C\delta\,(\eps t)^{-k/2}, \qquad t \ge \eps^{-1}.
\end{equation*}
\end{theorem}
\begin{proof}
Local well-posedness in $H^k$, $k>2$, gives a solution with
$(b,u)\in C([0,T_0];H^k)$ and $z\in C([0,T_0];H^{k-1})$. In particular
$t\mapsto\mathcal E_T(t)$ is continuous. Moreover, the solution can be
continued as long as $\norm{b}_{H^k}+\norm{u}_{H^k}$ remains bounded. Recall that \eqref{Bootstrap:1} as 
\begin{equation}
\mathcal E_T(t)= \mathcal{E}(t) + \frac{1}{\varepsilon} \int_0^t \mathcal{H}(s)\,ds<8\delta^2\qquad\text{for all }t\in[0,T].
\end{equation}
where $\mathcal{E}(t):= \norm{b(t)}_{H^k}^2+\norm{u(t)}_{H^k}^2+\norm{z(t)}_{H^{k-1}}^2$ and $\mathcal{H}(t):= \norm{u(t)}_{H^k}^2+\norm{z(t)}_{H^{k-1}}^2$.
Let
\[
T^\star:=\sup\big\{T>0:\ \text{the solution exists on }[0,T]\text{ and }
\eqref{Bootstrap:1}\text{ holds on }[0,T]\big\}.
\]
Since $\mathcal E_T(0)=\mathcal E(0)\le\delta^2<8\delta^2$, continuity gives
$T^\star>0$. Fix $T<T^\star$. Integrating \eqref{eq:energy} on $[0,t]$, $t\le T$, and
using $\mathcal E(0)\le \delta^2$,
\begin{align*}
     \mathcal{E}(t) + \frac{1}{2\varepsilon} \int_0^t \mathcal{H}(s)\,ds  & \le \mathcal E(0) + C\sup_{t\in [0,T]}\norm{b(t)}_{H^k}^2 \int_0^t \norm{\nabla u_2(s)}_{L^\infty}\,ds \\
    &\le \delta^2 + 8C\delta^2 \int_0^t \norm{\nabla u_2(s)}_{L^\infty}\,ds.
\end{align*}
Now, Corollary~\ref{cor:GC_k2} implies that
$\int_0^T\norm{\nabla u_2(s)}_{L^\infty}\,ds\le C_*\,\delta$, with $C_*$ independent of $T$ and $\eps$. Since $\delta\le \delta_0\ll 1$, choosing $\delta_0\le 1/(8CC_*)$, we have
\begin{equation*}
 \mathcal E_T(t)\le 2\delta^2(1+8CC_* \delta)\le4\delta^2<8\delta^2\qquad\text{for all }t\in[0,T].
\end{equation*}
This bound is uniform in $T<T^\star$. Assume by contradiction that
$T^\star<\infty$. Then $\norm{b}_{H^k}+\norm{u}_{H^k}$ is bounded on
$[0,T^\star)$, so the solution extends beyond $T^\star$.
\eqref{Bootstrap:1} holds on $[0,T^\star+\tau]$ for some $\tau>0$. This
contradicts the definition of $T^\star$, and therefore $T^\star=\infty$.\\

\noindent \underline{\emph{Convergence of $b(t)$}.}
Since the initial data satisfy $(b_{\rm in}, u_{\rm in}) \in H^{k}$ with $\|b_{\rm in}\|_{H^{k}(\D)}^2+\|u_{\rm in}\|_{H^{k}(\D)}^2 \le \delta^2$ and $\mathcal{E}_T(t) \le C \delta^2$, Proposition \ref{prop:L2_decay} implies that the solution $b(t)$ satisfies 
\begin{equation}
\FP(t)\le\frac{C\,\delta^2}{1+(\eps t)^{k}},\quad \text{for all}\; t>0.
\end{equation}
Then \eqref{eq:FP} gives the desired asymptotic convergence rate \eqref{conv_b_b*} of $b(t)$ to $b^*_{\rm in}$. 
\end{proof}
\section{Relaxation limit $\varepsilon\rightarrow 0$}
In this section, we study the relaxation limit $\eps \rightarrow 0$. Following \cite{BCP2022}, we consider the scaled unknowns
\begin{align}
    (\tilde b, \tilde \omega)(\tau, x, y):=(b, \eps^{-1}\omega)(t, x ,y), \quad \tau:=\eps t.
\end{align}
Accordingly, we denote
\[\tilde u(\tau, x, y):= \eps^{-1} u(t, x, y)=\nabla^\perp\Delta^{-1}\tilde\omega(\tau,x, y).\]
Plugging the scaled unknowns into the system in vorticity formulation yields the following equations:
\begin{equation}
    \label{eq:scaled}
    \begin{cases}
        \partial_\tau \tilde b - (-\Delta)^{-1}\partial_x \tilde\omega = - \tilde u \cdot \nabla \tilde b, \\
        \eps^2(\partial_\tau \tilde \omega + \tilde u \cdot \nabla \tilde \omega)=\partial_x \tilde b - \tilde \omega.
    \end{cases}
\end{equation}
From \eqref{Bootstrap:1}, {since $dt=d\tau/\eps$ and $u=\eps\tilde u$,} we deduce that the scaled variables satisfy
\[\norm{\tilde u}_{L^2_\tau H^{k}} \le C\delta,\qquad \norm{\tilde\omega}_{L^2_\tau H^{k-1}}\le C\delta,\]
which implies
\[{\eps^2\norm{\tilde\omega}_{L^2_\tau H^{k-1}}+}\eps^2\norm{\tilde u \cdot \nabla \tilde \omega}_{{L^1_\tau H^{k-2}}} {\le C\eps^2\delta} \rightarrow 0 \quad \text{as} \;\; \eps \rightarrow 0.\]
Therefore, {by the second equation in \eqref{eq:scaled}, $\tilde\omega-\partial_x\tilde b=-\eps^2(\partial_\tau\tilde\omega+\tilde u\cdot\nabla\tilde\omega)\to0$} in the sense of distributions.
Moreover, the uniform bounds
\[\|\tilde b\|_{L^\infty_\tau H^k} \le C\delta, \quad \|\partial_\tau \tilde b\|_{{L^2_\tau} H^{k-1}} \le C\delta,\]
ensure by compactness (Aubin-Lions lemma) that, for every $T>0$ and up to a subsequence, there exists $\bar b \in L^\infty(0,T;H^k)$ such that
\[\tilde b \rightarrow \bar b \quad \text{strongly in } \, C([0,T];H^{k'}_{\rm loc}(\D))\ \text{for any } k'<k. \]
Moreover, $\tilde u\rightharpoonup\bar u$ weakly in $L^2(0,T;H^k)$. Since $\tilde\omega-\partial_x\tilde b\to0$ in the sense of distributions, $\bar\omega=\partial_x\bar b$, namely $\bar u=-\nabla\bar p-\bar b\,e_2$ (Darcy's law). The nonlinear term $\tilde u\cdot\nabla\tilde b$ is the product of a weakly and a strongly (locally) converging sequence, so that it converges to $\bar u\cdot\nabla\bar b$ in the sense of distributions. Therefore $\bar b$ solves the IPM equation \eqref{eq:IPM_limit}
with initial data $\bar b(0, x, y)=b_{\rm in}(x, y)$. By uniqueness of $H^k, k>2$ solutions to IPM \cite{CGO2007} equation, the whole family $\tilde b$ converges, and the relaxation limit follows.

\subsection*{Acknowledgment} RB is supported by the GNAMPA group of INdAM. This is part of the PhD work of VC. 

\end{document}